\documentclass[a4paper,12pt]{amsart}

\usepackage[margin=2.5cm]{geometry}

\usepackage[english]{babel}
\usepackage[T1]{fontenc}

\usepackage{henrymath}

\usepackage{graphicx}
\usepackage{tikz}

\usepackage{csquotes}
\usepackage[
    maxbibnames=99,
    giveninits=true,
    doi=false,
    isbn=false,
    url=false
]{biblatex}
\AtEveryBibitem{%
    \clearlist{location}%
    \clearfield{month}%
    \clearfield{day}%
    \clearname{editora}%
    \clearfield{editoratype}%
    \clearfield{eprint}%
    \clearfield{eprinttype}%
}
\numberwithin{equation}{section}

\usepackage{amsthm}

\theoremstyle{plain}
\newtheorem{theorem}{Theorem}[section]
\newtheorem{proposition}[theorem]{Proposition}
\newtheorem{lemma}[theorem]{Lemma}
\newtheorem{corollary}[theorem]{Corollary}

\theoremstyle{definition}

\theoremstyle{remark}
\newtheorem{remark}[theorem]{Remark}
\newcommand{\D}{D} 
\newcommand{\disk}{\mathcal{D}} 
\newcommand{\E}{E} 
\newcommand{\lift}{L} 
\newcommand{\T}{\mathcal{T}} 
\newcommand{\Ob}{\mathcal{O}} 
\newcommand{\MIT}{\mathrm{MIT}} 
\newcommand{\inter}{\mathrm{i}} 
\newcommand{\exter}{\mathrm{e}} 

\title{Resonances in the infinite mass limit}

\author{Henry DUMANT}
\address{Univ. Bordeaux, CNRS, Bordeaux INP, IMB, UMR 5251, F-33400 Talence, France }
\email{henry.dumant@math.u-bordeaux.fr}

\date{\today}

\subjclass[2020]{}
\keywords{}

\begin{document}

\begin{abstract} 
    We study the large mass limit of resonances for three-dimensional Dirac operators. We first derive a boundary layer expansion for the resolvent of a Dirac operator with a large mass barrier, refining the convergence toward the MIT bag model and identifying the first-order correction. Using analytic distortions and a finite-dimensional reduction, we then show that semisimple resonances of the limiting MIT bag operator generate resonances of the finite-mass operator and obtain their first-order asymptotics. Finally, in the well-in-the-island configuration, we derive a resonance expansion for the localized propagator and prove that the corresponding resonance widths are exponentially small in the mass parameter.
\end{abstract}

\maketitle

\section{Introduction}

\subsection*{Background}

One of the fundamental features of quantum chromodynamics (QCD) is the confinement of quarks: although quarks are the elementary constituents of hadrons, they are not observed as isolated particles.
Describing this confinement while preserving the relativistic nature of the theory led to the development of several phenomenological models.
An early example is due to Bogolioubov \cite{bogolioubovModeleQuarksQuasiindependants1968}, who described baryons as systems of three quarks moving quasi-independently in a common field. 
The individual quarks are governed by Dirac equations and confinement is produced, in a spherically symmetric model, by a Lorentz-scalar potential, i.e. a potential acting as a position-dependent mass. 
In a model developed by Chodos, Jaffe, Johnson, Thorn and Weisskopf in \cite{chodosNewExtendedModel1974}, a hadron is represented by a bounded region $\Omega\subset\R^3$, called the \emph{bag}, in which quarks are confined. 
Each quark is described by a spinor $\psi$ satisfying a Dirac equation in $\Omega$ together with the MIT boundary condition 
\begin{equation*}
    (-i\beta\alpha\cdot n)\psi_{\vert\partial\Omega}=\psi_{\vert\partial\Omega},
\end{equation*}
where $n$ denotes the outward unit normal to $\partial\Omega$ and $\beta$ and $\alpha:=(\alpha_1,\alpha_2,\alpha_3)$ are the usual Dirac matrices. 
This condition prevents the flux of quarks through the boundary.

A natural way to derive such a boundary condition would be to replace the artificial boundary of the bag by a barrier whose strength tends to infinity. 
This is familiar in non-relativistic quantum mechanics: for a Schr\"odinger particle, an increasingly high potential barrier suppresses penetration into the forbidden region and the infinite-barrier limit leads to a Dirichlet boundary condition. 
For the Dirac equation, the situation is more subtle: due to the Klein paradox, a sufficiently high electrostatic barrier may connect the positive and negative energy continua, allowing propagation rather than confinement; see for instance \cite{thallerDiracEquation1992}. 
A successful alternative is to perturb the free Dirac operator in $\R^3$ by the Lorentz-scalar potential $M\beta\indic_{\R^3\setminus\Omega}$ and let the parameter $M$ tend to infinity.

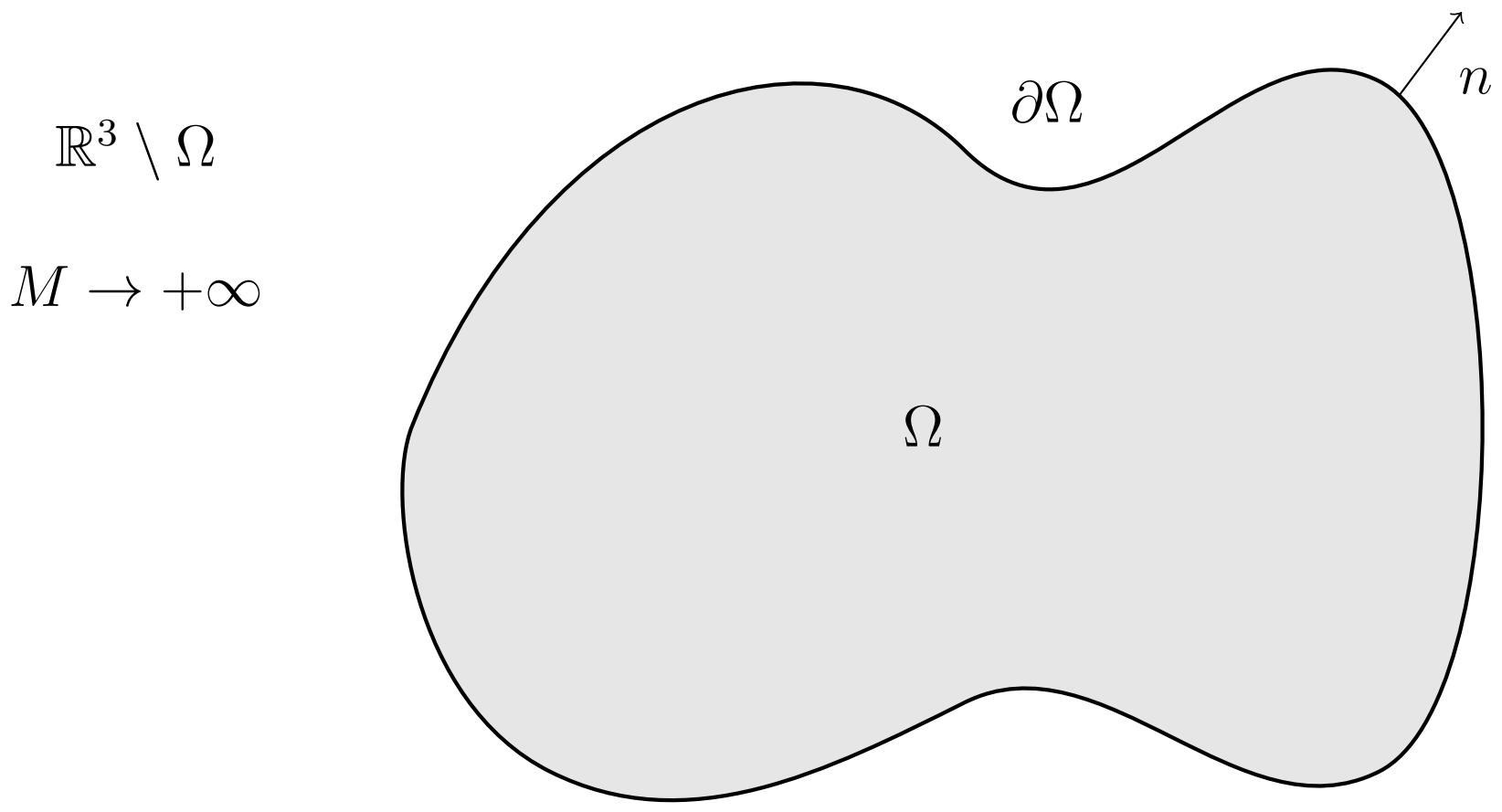
\begin{figure}[htbp]
    \centering
    \begin{tikzpicture}
        \fill[gray!20] 
            (0,0) 
            .. controls (1,2.5) and (3,3) .. (4,2)
            .. controls (5,1) and (6,3) .. (7,2.5)
            .. controls (8,2) and (8,-2) .. (7,-2.5)
            .. controls (6,-3) and (5,-1.5) .. (4,-2)
            .. controls (3,-2.5) and (2,-3) .. (1,-2.5)
            .. controls (0,-2) and (-0.2,-0.5) .. (0,0);
        
        \draw[thick] 
            (0,0) 
            .. controls (1,2.5) and (3,3) .. (4,2)
            .. controls (5,1) and (6,3) .. (7,2.5)
            .. controls (8,2) and (8,-2) .. (7,-2.5)
            .. controls (6,-3) and (5,-1.5) .. (4,-2)
            .. controls (3,-2.5) and (2,-3) .. (1,-2.5)
            .. controls (0,-2) and (-0.2,-0.5) .. (0,0);
        
        \draw[->] (7.15,2.4) -- (7.6,3);

        \node at (-2,2) {$\R^3\setminus\Omega$};
        \node at (-2,1) {$M\rightarrow+\infty$};
        \node at (3.7,0) {$\Omega$};
        \node at (4.6,2.35) {$\partial\Omega$};
        \node at (7.7,2.5) {$n$};
    \end{tikzpicture}
    \caption{The MIT bag and its infinite mass approximation.}
    \label{bag}
\end{figure}

The mathematical study of the MIT bag model and of the infinite mass limit has received considerable attention. 
The self-adjointness and spectral properties of the MIT bag operator have been studied both in dimension three \cite{ourmieres-bonafosStrategySelfadjointnessDirac2018} and for its two-dimensional analogue \cite{benguriaSelfAdjointnessTwoDimensionalDirac2017}. 
The infinite mass limit has subsequently been justified in both dimensions. 
In dimension three, \cite{arrizabalagaMITBagModel2019} obtained an expansion of spectral quantities associated with the finite mass Hamiltonian up to order $M^{-1}$, while \cite{stockmeyerInfiniteMassBoundary2018} proved the convergence of spectral projections and the resulting convergence of eigenvalues in dimension two. 
Norm resolvent convergence was obtained in dimension two in \cite{barbarouxResolventConvergenceDirac2019}, with a convergence rate of order $M^{-1/2}$, whereas the three-dimensional case has also been considered in \cite{benhellalPoincareSteklovMap2024}. 
The infinite mass construction provides a relativistic confinement mechanism whose non-relativistic limit recovers the usual hard-wall model. 
Indeed, the MIT bag model converges to the Dirichlet Laplacian in the non-relativistic limit; see \cite{arrizabalagaMITBagModel2017,behrndtNonrelativisticLimitGeneralized2024}.

\subsection*{Motivation}

Assume now that the bag has two components $\Omega=\Omega_\inter\cup\Omega_\exter$, where $\Omega_\inter$ is bounded and $\Omega_\exter$ is unbounded and connected. 
Borrowing the terminology of Helffer and Sj\"ostrand \cite{helfferResonancesLimiteSemiclassique1986}, one may think of $\Omega_\inter$ as a \emph{well} in the \emph{island} $\R^3\setminus\Omega_{\rm e}$, surrounded by the \emph{sea} $\Omega_\exter$.

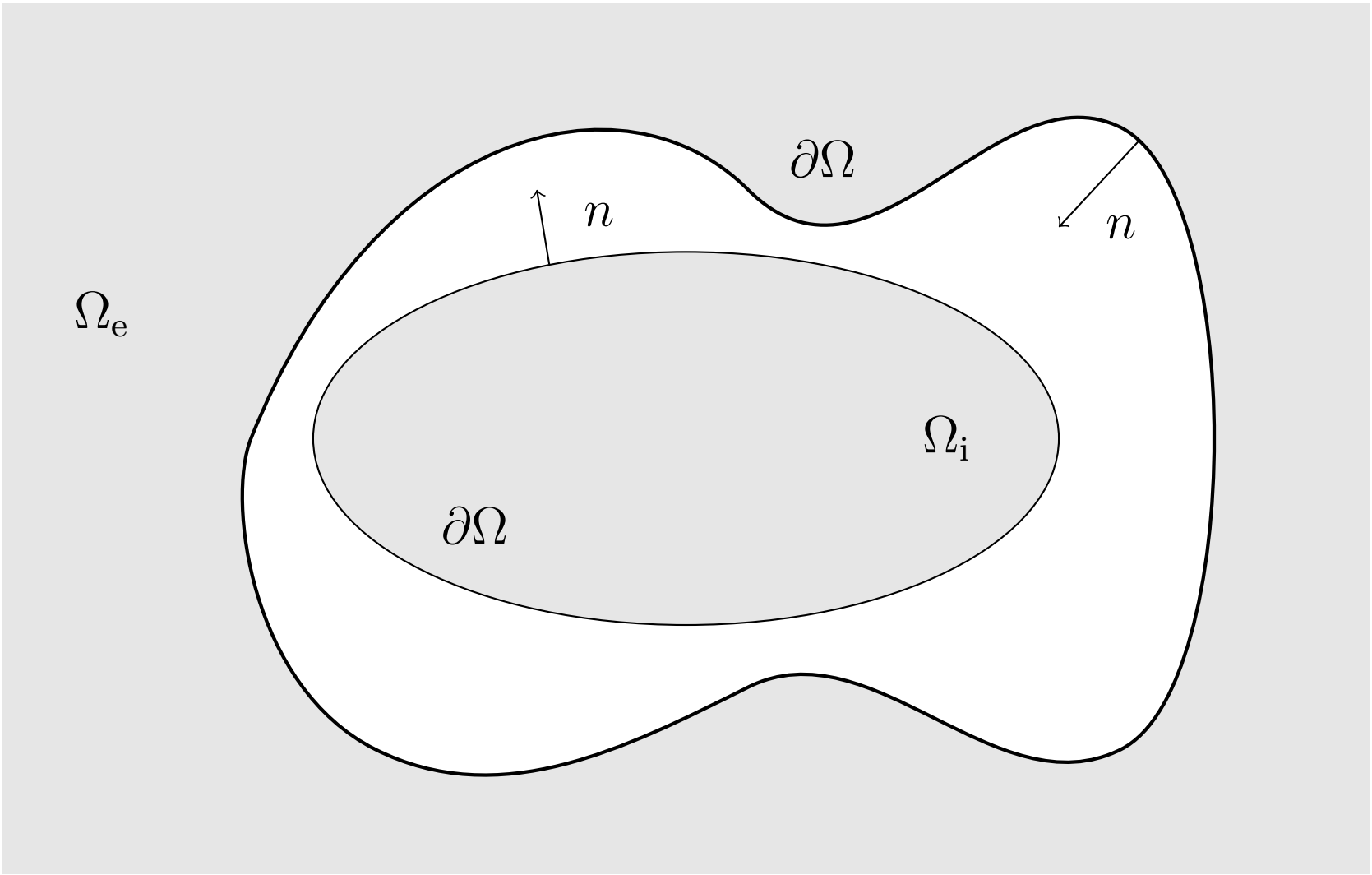
\begin{figure}[htbp]
    \centering
    \begin{tikzpicture}

        \fill[gray!20] (-2,-3.5) rectangle (9,3.5);

        \fill[white] 
          (0,0) 
          .. controls (1,2.5) and (3,3) .. (4,2)
          .. controls (5,1) and (6,3) .. (7,2.5)
          .. controls (8,2) and (8,-2) .. (7,-2.5)
          .. controls (6,-3) and (5,-1.5) .. (4,-2)
          .. controls (3,-2.5) and (2,-3) .. (1,-2.5)
          .. controls (0,-2) and (-0.2,-0.5) .. (0,0);

        \draw[thick] 
          (0,0) 
          .. controls (1,2.5) and (3,3) .. (4,2)
          .. controls (5,1) and (6,3) .. (7,2.5)
          .. controls (8,2) and (8,-2) .. (7,-2.5)
          .. controls (6,-3) and (5,-1.5) .. (4,-2)
          .. controls (3,-2.5) and (2,-3) .. (1,-2.5)
          .. controls (0,-2) and (-0.2,-0.5) .. (0,0);

        \filldraw[fill=gray!20] (3.5,0) ellipse (3cm and 1.5cm);

        \draw[->] (2.4,1.4) -- (2.3,2);
        \draw[->] (7.15,2.4) -- (6.5,1.7);

        \node at (-1.2,1) {$\Omega_{\rm e}$};
        \node at (5.6,0) {$\Omega_{\rm i}$};
        \node at (4.6,2.25) {$\partial\Omega$};
        \node at (1.8,-0.7) {$\partial\Omega$};
        \node at (7,1.7) {$n$};
        \node at (2.8,1.8) {$n$};

    \end{tikzpicture}
    \caption{The well in the island.}
    \label{WellInTheIsland}
\end{figure}

The MIT bag model on $\Omega_{\rm i}$ has discrete spectrum, while that on $\Omega_{\rm e}$ has continuous spectrum. 
Hence the limiting MIT bag model has embedded eigenvalues of finite multiplicity. 
On the other hand, the finite mass Hamiltonian has purely continuous spectrum since the perturbation $M\beta\indic_{\R^3\setminus\Omega}$ has compact support. 
This raises the question: where do these embedded eigenvalues come from? 
Resonances provide a natural answer. 
The emergence of resonances from embedded eigenvalues is a classical mechanism in resonance theory and has been studied, for instance, in perturbative settings in \cite{hunzikerResonancesMetastableStates1990,astaburuagaDynamicalResonancesSSF2008}.

\subsection*{Main results}

Let us give informal statements and a brief description of the main results of this paper.
Let $\Omega$ be a smooth open set of $\R^3$ with $\partial\Omega$ bounded. 
For $M\geq 0$ consider 
\begin{equation*}
    H(M):=\beta-i\alpha\cdot\nabla+M\indic_{\R^3\setminus\Omega}\beta \mbox{ with domain } H^1(\R^3):=H^1(\R^3,\C^4).
\end{equation*}
Consider also the MIT bag operator in $\Omega$
\begin{equation*}
    \D:=\beta-i\alpha\cdot\nabla \mbox{ with domain } \MIT(\Omega):=\set{\psi\in H^1(\Omega)\mbox{, } (-i\beta\alpha\cdot n)\psi=\psi \mbox{ on }\partial\Omega}.
\end{equation*}
One can check that the spectra of both $H(M)$ and $\D$ are contained in
\begin{equation*}
    \sigma_0:=(-\infty,-1]\cup[1,+\infty)
\end{equation*}
but their nature changes according to the properties of $\Omega$. 

We first refine the infinite mass approximation. 
As observed in \cite{chodosNewExtendedModel1974}, replacing the boundary of the bag by a large exterior mass leads to exponential decay of the Dirac field outside the bag, already revealing a boundary layer.
We make this analysis quantitative.

\medskip

\textbf{Boundary layer expansion [Corollary \ref{Asymptotic}, Theorem \ref{RefinedAsymptotic}].}
\textit{ The resolvent $H(M)^{-1}$ admits an approximation in terms of the resolvent $\D^{-1}$, with the optimal error $O(M^{-1/2})$.
When localized in $\Omega$, $H(M)^{-1}$ admits a second-order expansion around $\D^{-1}$, with an explicit first correction of order $M^{-1}$.}

\medskip

The first correction in this expansion involves the geometry of the boundary and a natural tangential operator.
In the spherically symmetric case, the latter is related to the spin-orbit operator (see \cite{thallerDiracEquation1992}).

In the case where $\Omega$ is bounded, one can use the resolvent expansion and adapt the techniques of Bruneau and Carbou \cite{bruneauSpectralAsymptoticLarge2002} to obtain asymptotic expansions of the eigenvalues of $H(M)$.
In this work, we are interested in the more subtle case where $\Omega$ is the exterior of a general obstacle.
Since the operators involved then have continuous spectrum, the relevant spectral objects are instead their resonances.  

\medskip

\textbf{Resonance asymptotics [Theorem \ref{ResonanceAsymptotic}].}
\textit{Fix a semi-simple resonance of $\D$ of multiplicity $m_\infty$.
For $M$ sufficiently large, exactly $m_\infty$ resonances of $H(M)$ converge to the target resonance, counted with algebraic multiplicity.
We determine the first correction to this convergence, of order $M^{-1}$.}

\medskip
We characterize the resonances as discrete eigenvalues of analytically distorted operators and extend the preceding resolvent expansion to this setting.
The asymptotics are obtained through a finite-dimensional reduction, which allows us to apply the classical perturbation theory of semi-simple eigenvalues developed by Kato \cite{katoPerturbationTheoryLinear1995}.
The first correction, of order $M^{-1}$, is expressed in terms of the tangential operator appearing in the resolvent expansion.
This can be compared with the large coupling asymptotics obtained by Bruneau and Carbou \cite{bruneauSpectralAsymptoticLarge2002} for Schr\"odinger operators in bounded domains, where the first correction to the limiting Dirichlet eigenvalues involves the normal derivatives of the limiting eigenfunctions.

Finally, we return to the well-in-the-island configuration. 
An eigenvalue of the MIT bag operator on $\Omega_{\rm i}$ corresponds to a semi-simple eigenvalue of $\D$, and the preceding result shows that it arises as the limit of resonances of $H(M)$. 
This answers the question raised above. We can moreover relate these resonances to the time evolution.
The point of view that resonances should appear in expansions of the propagator goes back to Lax and Phillips \cite{laxScatteringTheory1964} and has since been developed in various settings; see for instance \cite{herbstExponentialDecayStark1980,tangResonanceExpansionsScattered2000,burqResonanceExpansionsSemiClassical2001}.

\medskip

\textbf{Propagator expansion [Theorem \ref{PropagatorExpansion}].} \textit{The propagator $e^{-itH(M)}$, localized in energy near an interior MIT eigenvalue and on the corresponding eigenspace, admits a resonance expansion with remainder $O(M^{-2}t^{-\infty})$.}

\medskip

This provides a dynamical interpretation of the resonances appearing in the large mass limit and of their widths as decay rates.

The remaining question is therefore the size of these widths.
We estimate them through a tunneling argument.
In the Schr\"odinger setting with a smooth barrier potential, Helffer and Sj\"ostrand \cite{helfferResonancesLimiteSemiclassique1986} showed that the widths of resonances associated with a well surrounded by a potential barrier are exponentially small and related to the Agmon geometry of the barrier.
Similar semiclassical tunneling questions for Dirac operators with smooth electrostatic potentials were studied in \cite{parisseResonancesPourLoperateur1991,parisseResonancesPourLoperateur1992}.
After deriving an Agmon-type estimate adapted to the large mass regime, we prove the following statement.

\medskip

\textbf{Tunneling through the mass barrier [Theorem \ref{Tunneling}].}
\textit{The widths of the resonances emerging from an interior MIT eigenvalue are exponentially small in $M$, with an exponential rate related to the width of the mass barrier.}

\medskip

The well-in-the-island picture can therefore be summarized as follows.
The infinite mass limit produces embedded eigenvalues carried by $\Omega_{\rm i}$.
For large finite mass, these eigenvalues are approximated by resonances of $H(M)$ whose widths are exponentially small.
The corresponding dynamics is thus governed, on exponentially long time scales, by metastable states which approach the perfectly confined states of the infinite mass model.

\section{Boundary layer expansion}

The goal of this section is to derive asymptotic expansions of the resolvent $H(M)^{-1}$ in the large-mass regime $M\rightarrow+\infty$. 
Throughout the section, $\Omega$ is an arbitrary smooth open subset of $\R^3$ with bounded boundary $\Sigma:=\partial\Omega$. 
The analysis is based on the study of the boundary layer that arises in $\Ob:=\R^3\setminus\Omega$ near $\Sigma$. 
We first obtain a resolvent approximation and then refine the analysis to derive a second-order expansion for the resolvent localized in $\Omega$. 

We shall frequently use an equivalent formulation of the MIT boundary condition in terms of spectral projections. 
Given $s\in\Sigma$, one has $(-i\beta\alpha\cdot n(s))^2=I_4$ by the anticommutation relations of the Dirac matrices. 
Therefore, the spectral projections of $-i\beta\alpha\cdot n(s)$ associated with $\pm1$ are
\begin{equation*}
    P^\pm(s):=\frac12(I_4\mp i\beta\alpha\cdot n(s)).
\end{equation*}
With this notation, if $\psi\in H^1(\Omega)$ then $\psi\in\MIT(\Omega)$ if and only if $P^-\psi=0$ on $\Sigma$, or equivalently $P^+\psi=\psi$ on $\Sigma$.

\subsection{First-order asymptotic}\label{BL1} 

We first give a heuristic description of the boundary layer.
This leads to a formal profile of the first term of the resolvent expansion.
The construction is then turned into quantitative estimates using the transmission Lemma \ref{TransmissionEstimate}.

\subsubsection{Appearance of a boundary layer}

Let $\phi\in L^2(\R^3)$ be a source term. 
Let us briefly explain the expected structure of the solution $\psi_M:=H(M)^{-1}\phi$. 
As $M\to+\infty$, one expects $\psi_{M\vert\Omega}$ to converge to the solution $\psi:=\D^{-1}\phi_{\vert\Omega}$ while $\psi_{M\vert\Ob}$ tends to zero. 
Since $\psi_M\in H^1(\R^3)$, the restrictions $\psi_{M\vert\Omega}$ and $\psi_{M\vert\Ob}$ have the same trace on the common boundary $\Sigma$ of $\Omega$ and $\Ob$. 
However, in general, their expected limits have different traces since $\psi_{\vert\Sigma}\neq0$. 
Consequently, the transition cannot occur abruptly but must instead take place inside a thin neighborhood of $\Sigma$, the so-called boundary layer.

Let us determine the thickness $\ell$ of this layer. Since $\psi_M$ varies over a distance of order $\ell$, normal derivatives are expected to be of the same order as $\psi_M/\ell$. Moreover, on $\Ob$
\begin{equation}\label{MainEquationO}
    ((1+M)\beta-i\alpha\cdot\nabla)\psi_M
    =\phi.
\end{equation}
Since $\phi$ is independent of $M$, balancing the differential and mass terms in \eqref{MainEquationO} shows that $\ell$ is of order $1/M$.

Finally, $\psi_{M\vert\Ob}$ is expected to vary rapidly in the normal direction near $\Sigma$, while no comparable variation is expected in the tangential directions. 
The boundary layer can therefore be described in terms of the distance to $\Sigma$, rescaled according to the length scale $1/M$ identified above. 
This discussion motivates the ansatz
\begin{equation}\label{ANSATZ0}
    \left\{
    \begin{array}{ll}
        \psi_M(x)\simeq\psi(x) &\mbox{ for } x\in\Omega\\
        
        \psi_M(x)\simeq v(x,Md(x,\Sigma)) &\mbox{ for } x\in\Ob \mbox{ close to } \Sigma
    \end{array}
    \right.
\end{equation}
where the profile $v(x,t)$ and its derivatives are assumed to have limits as $t\to+\infty$. 
Here and below, the symbol $\simeq$ is used in the formal sense of equality up to terms that are neglected in the asymptotic expansion under consideration.

\subsubsection{Formal determination of the profile}

We start by deriving the equation satisfied by the profile $v$. 
Recall that, for $x\in\Ob$ close to $\Sigma$, the distance function is differentiable at $x$, with gradient $\nu(x)$ satisfying $\abs{\nu(x)}=1$. 
Inserting the second line of \eqref{ANSATZ0} into \eqref{MainEquationO} and using the chain rule, we find
\begin{align*}
    \phi(x)&\simeq(1+M)\beta v(x,Md(x,\Sigma))-i(\alpha\cdot\nabla_x)v(x,Md(x,\Sigma))
    -iM\alpha\cdot\nu(x)\,
    \partial_t v(x,Md(x,\Sigma))\\
    &=(\beta-i\alpha\cdot\nabla_x)v(x,Md(x,\Sigma))+M\left(
    \beta v(x,Md(x,\Sigma))
    -i\alpha\cdot\nu(x)\,
    \partial_t v(x,Md(x,\Sigma))
    \right).
\end{align*}
Multiplying by $\beta/M$ and retaining only the leading-order terms gives
\begin{equation*}
    v(x,Md(x,\Sigma))
    -i\beta\alpha\cdot\nu(x)\partial_t v(x,Md(x,\Sigma))
    \simeq0.
\end{equation*}
Since $(-i\beta\alpha\cdot\nu(x))^2=I_4$, a natural candidate for the profile is therefore
\begin{align*}
    v(x,t)&=e^{-t(-i\beta\alpha\cdot\nu(x))}v(x,0)\\
    &=\frac{e^t}{2}(I_4+i\beta\alpha\cdot\nu(x))v(x,0)+\frac{e^{-t}}{2}(I_4-i\beta\alpha\cdot\nu(x))v(x,0)
\end{align*}
where the second equality follows from the spectral decomposition of $-i\beta\alpha\cdot\nu(x)$. 
Since $v(x,t)$ has a limit as $t\to+\infty$, the coefficient of the growing mode must vanish, and hence
\begin{equation}\label{vLayer}
    v(x,t)=\frac{e^{-t}}{2}(I_4-i\beta\alpha\cdot\nu(x))v(x,0).
\end{equation}
Finally, evaluating the ansatz \eqref{ANSATZ0} on $\Sigma$ gives, for all $s\in\Sigma$,
\begin{equation}\label{vBoundary}
    v(s,0)=\psi(s).
\end{equation}

\subsubsection{Estimates} 

Let us provide the rigorous counterpart of the formal profile $v$ (see \eqref{vLayer} and \eqref{vBoundary}). 
We recall (see \cite[Appendix 14.6]{gilbargEllipticPartialDifferential2001}) that there exists a bounded open neighborhood $\T$ of $\Sigma$ and a real-valued function $\delta\in C^\infty(\T)$ such that 
\begin{equation}\label{DistanceProperties}
    \left\{
        \begin{array}{ll}
            \delta(x)=d(x,\Sigma) &\mbox{ for } x\in\Ob\cap\T\\
            \abs{\nabla \delta(x)}=1 &\mbox{ for } x\in\T\\
            \nabla \delta(s)=n(s) &\mbox{ for } s\in\Sigma
        \end{array}.
    \right.
\end{equation}

\begin{figure}[ht]
    \centering
    \begin{tikzpicture}[scale=1.1]

        \draw[thick]
        (-5,0)
        .. controls (-3,1.2) and (-1,1.2) .. (0,0)
        coordinate[pos=0.3] (s)
        .. controls (1,-1.2) and (3,-1.2) .. (5,0)
        coordinate[pos=0.7] (p);

        \draw[dashed]
        (-5,1)
        .. controls (-3,2.2) and (-1,2.2) .. (0,1)
        .. controls (1,-0.2) and (3,-0.2) .. (5,1);

        \draw[dashed]
        (-5,-1)
        .. controls (-3,0.2) and (-1,0.2) .. (0,-1)
        .. controls (1,-2.2) and (3,-2.2) .. (5,-1);

        \node at (-4,-1.4) {$\Omega$};
        \node at (4,1.4) {$\Ob$};
        \node at (-4,-0.2) {$\T$};
        \node at (-1,0.5) {$\Sigma$};

        \fill (s) circle (1.5pt);
        \node[below left] at (s) {$s$};

        \draw[->,thick]
        (s) -- ++(-0.2,0.9)
        node[midway,left] {$n(s)$};

        \fill (p) circle (1.5pt);
        \node[below left] at (p) {};

        \draw[densely dotted]
        (p) -- node[midway,left] {$\delta(x)=d(x,\Sigma)$} ++(-0.15,0.6)
        coordinate (x);

        \fill (x) circle (1.5pt);
        \node[above right] at (x) {$x$};

    \end{tikzpicture}
    \caption{Tubular neighborhood $\mathcal T$ of $\Sigma$.}
    \label{fig:tubular-neighborhood}
\end{figure}
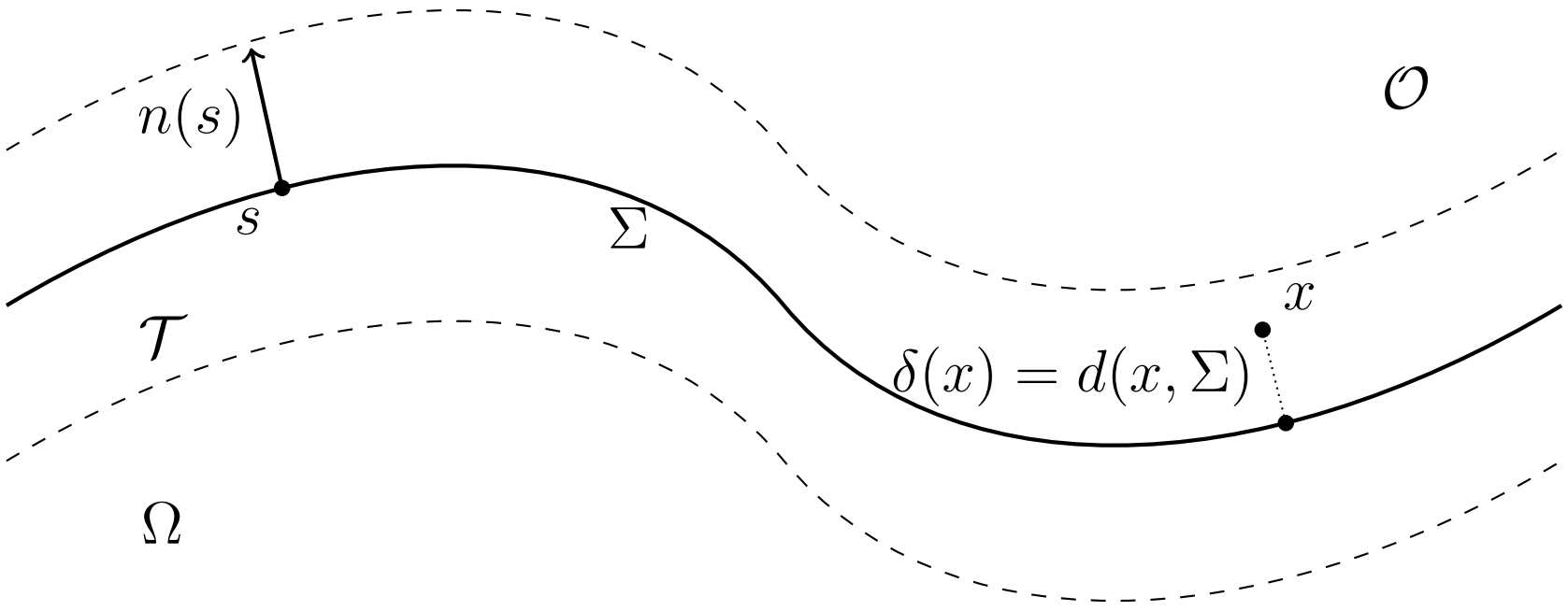

For $x\in\T$, we set $B(x):=-i\beta\alpha\cdot\nabla\delta(x)$ and denote by
\begin{equation*}
    Q^\pm(x):=\frac12(I_4\pm B(x))
\end{equation*}
its spectral projections. 
For $\phi\in L^2(\Omega)$ and $x\in\Ob$ we define
\begin{equation*}
    (V_M\phi)(x):=e^{-Md(x,\Sigma)}(V_0\phi)(x)
\end{equation*}
with
\begin{equation*}
    (V_0\phi)(x):=\left\{
    \begin{array}{ll}
        \chi(x)Q^+(x)\E_\Ob(\D^{-1}\phi)_{\vert\Sigma}(x) &\mbox{ if } x\in\Ob\cap\T \\
        0 &\mbox{ otherwise} 
    \end{array}
\right.
\end{equation*}
where 
\begin{itemize}
    \item $\chi\in C^\infty_c(\T)$ and $\chi=1$ on a neighborhood of $\Sigma$ ;
    \item $\E_\Ob$ is a right inverse of the trace which is bounded from $H^{s-1/2}(\Sigma)$ to $H^s(\Ob)$ for $s\geq 1$ (see \cite[Theorem 1.5.1.2]{grisvardEllipticProblemsNonsmooth2011}). 
\end{itemize}

Here is the first main result of the paper. 
Denote by $r_X$ the restriction operator to $X$ and by $e_X$ the extension operator by zero outside $X$.

\begin{theorem}\label{Asymptotics}
    The following asymptotics hold as $M\rightarrow+\infty$ 
    \begin{equation}\label{AsymptoticOmega}
        r_\Omega H(M)^{-1}=\D^{-1} r_\Omega+O\left(\frac{1}{\sqrt{M}}\right) \mbox{ in } \op(L^2(\R^3),L^2(\Omega)),
    \end{equation}
    \begin{equation}\label{AsymptoticO}
        r_\Ob H(M)^{-1}=V_Mr_\Omega+O\left(\frac{1}{M}\right) \mbox{ in } \op(L^2(\R^3),L^2(\Ob)),
    \end{equation}
    \begin{equation}\label{AsymptoticOmegaSobolev}
        r_\Omega H(M)^{-1}e_\Omega=\D^{-1}+O\left(\frac{1}{M}\right) \mbox{ in } \op(H^1(\Omega),L^2(\Omega)),
    \end{equation}
    \begin{equation}\label{AsymptoticOSobolev}
        r_\Ob H(M)^{-1}e_\Omega=V_M+O\left(\frac{1}{M^{3/2}}\right) \mbox{ in } \op(H^1(\Omega),L^2(\Ob)).
    \end{equation}
\end{theorem}

The main tool of the proof of Theorem \ref{Asymptotics} is the following
\begin{lemma}\label{TransmissionEstimate}
    Let $M\geq 0$ and $h\in L^2(\Ob)$. If $f\in H^1(\Omega)$ and $g\in H^1(\Ob)$ solve
    \begin{equation*}
        \left\{
            \begin{array}{ll}
                (\beta-i\alpha\cdot\nabla)f=0 &\mbox{ in } \Omega\\
                ((1+M)\beta-i\alpha\cdot\nabla)g=h &\mbox{ in } \Ob\\
                f=g &\mbox{ on } \Sigma
            \end{array}.
        \right.
    \end{equation*}
    then
    \begin{equation*}
        \norm{f}_{L^2(\Omega)}\leq\dfrac{1}{\sqrt{M+1}}\norm{h}_{L^2(\Ob)} \mbox{ and } \norm{g}_{L^2(\Ob)}\leq\dfrac{1}{M+1}\norm{h}_{L^2(\Ob)}.
    \end{equation*}
\end{lemma}

\begin{proof} An integration by parts yields
    \[\ps{\beta f}{(-i\alpha\cdot\nabla)f}_{L^2(\Omega)}=-\ps{(-i\alpha\cdot\nabla)f}{\beta f}_{L^2(\Omega)}+\ps{f}{(-i\beta\alpha\cdot n)f}_{L^2(\Sigma)}\]
    and since $(-i\alpha\cdot\nabla)f=-\beta f$ we get
    \begin{equation}\label{fL2}
        -2\norm{f}_{L^2(\Omega)}^2=\ps{f}{(-i\beta\alpha\cdot n)f}_{L^2(\Sigma)}.
    \end{equation}
    Similarly, taking into account that the outward pointing normal of $\Ob$ is $-n$, 
    \[\ps{\beta g}{(-i\alpha\cdot\nabla)g}_{L^2(\Ob)}=-\ps{(-i\alpha\cdot\nabla)g}{\beta g}_{L^2(\Ob)}-\ps{g}{(-i\beta\alpha\cdot n)g}_{L^2(\Sigma)}\]
    and since $(-i\alpha\cdot\nabla)g=h-(1+M)\beta g$ we get
    \begin{equation}\label{gL2}
        2\Re\ps{\beta g}{h}_{L^2(\Ob)}-2(1+M)\norm{g}^2_{L^2(\Ob)}=-\ps{g}{(-i\beta\alpha\cdot n)g}_{L^2(\Sigma)}.
    \end{equation}
    Combining \eqref{fL2} and \eqref{gL2} with the fact that $f=g$ on $\Sigma$, we obtain
    \[\norm{f}_{L^2(\Omega)}^2+(1+M)\norm{g}^2_{L^2(\Ob)}=\Re\ps{\beta g}{h}_{L^2(\Ob)}\]
    and hence the Cauchy--Schwarz inequality yields
    \begin{equation}\label{fgL2}
        \norm{f}_{L^2(\Omega)}^2+(1+M)\norm{g}^2_{L^2(\Ob)}\leq\norm{g}_{L^2(\Ob)}\norm{h}_{L^2(\Ob)}.
    \end{equation}
    The estimate on $g$ follows immediately.
    Inserting it into \eqref{fgL2} yields the estimate on $f$.
\end{proof}

The proof of Theorem \ref{Asymptotics} also relies on the following estimate, whose proof is postponed to the appendix \ref{MultiplicationEstimates}.

\begin{lemma}\label{ExponentialEstimate}
    The following asymptotic holds as $M\to+\infty$
    \begin{equation*}
        e^{-Md(x,\Sigma)}=O\left(\frac{1}{\sqrt{M}}\right) \mbox{ in } \op(H^1(\Ob),L^2(\Ob)).
    \end{equation*}
\end{lemma}

We are now able to prove Theorem \ref{Asymptotics}. 

\begin{proof}
    We first prove that, for $\phi\in L^2(\Omega)$,
    \begin{equation*}
        \left\{
            \begin{array}{ll}
                ((1+M)\beta-i\alpha\cdot\nabla)(V_M\phi)(x)
                =e^{-Md(x,\Sigma)}(\beta-i\alpha\cdot\nabla)(V_0\phi)(x)
                &\mbox{ for } x\in\Ob\\
                (V_M\phi)(s)=(\D^{-1}\phi)(s)
                &\mbox{ for } s\in\Sigma
            \end{array}.
        \right.
    \end{equation*}
    First, since $V_0\phi\in H^1(\Ob)$ and its support is compactly contained in $\T$, where the distance function agrees with $\delta$, we have $V_M\phi\in H^1(\Ob)$.
    In $\Ob\cap\T$, from $V_M\phi=e^{-M\delta}V_0\phi$ we compute 
    \begin{align*}
        ((1+M)\beta-i\alpha\cdot\nabla)V_M\phi&=(1+M)e^{-M\delta}\beta V_0\phi+iMe^{-M\delta}(\alpha\cdot\nabla\delta)V_0\phi-ie^{-M\delta}(\alpha\cdot\nabla)V_0\phi\\
        &=e^{-M\delta}(\beta-i\alpha\cdot\nabla)V_0\phi+2Me^{-M\delta}\beta Q^-V_0\phi.
    \end{align*}
    Since $Q^-V_0\phi=0$, this yields the desired identity. 
    Lastly, since $Q^+=P^+$ on $\Sigma$ and $\D^{-1}\phi\in\MIT(\Omega)$, we have the trace property $V_0\phi=\D^{-1}\phi$ on $\Sigma$.
    
    Let $\phi\in L^2(\R^3)$. 
    We define 
    \begin{equation*}
        \left\{
            \begin{array}{ll}
                f:=(r_\Omega H(M)^{-1}-\D^{-1}r_\Omega)\phi,\\
                g:=(r_\Ob H(M)^{-1}-V_M r_\Omega)\phi.
            \end{array}
        \right.
    \end{equation*}
    Obviously $f\in H^1(\Omega)$ and $(\beta-i\alpha\cdot\nabla)f=0$. 
    By the above discussion, $g\in H^1(\Ob)$ and $f=g$ on $\Sigma$. 
    Also, setting $h:=((1+M)\beta-i\alpha\cdot\nabla)g$, we get for all $x\in\Ob$
    \begin{equation*}
        h(x)=\phi(x)
        -e^{-Md(x,\Sigma)}
        (\beta-i\alpha\cdot\nabla)(V_0r_\Omega\phi)(x).
    \end{equation*}
    In particular
    \begin{equation*}
        \norm{h}_{L^2(\Ob)}\leq\norm{\phi}_{L^2(\R^3)}
        +\norm{V_0r_\Omega\phi}_{H^1(\Ob)}.
    \end{equation*}
    From the regularizing property $\D^{-1}\in\op(L^2(\Omega),H^1(\Omega))$ (see \cite[Corollary A.1]{dumantAbsenceRealResonances2025}), we deduce the mapping property $V_0\in\op(L^2(\Omega),H^1(\Ob))$. 
    Hence 
    \begin{equation*}
        \norm{h}_{L^2(\Ob)}\lesssim\norm{\phi}_{L^2(\R^3)}.
    \end{equation*}
    The application of Lemma \ref{TransmissionEstimate} yields \eqref{AsymptoticOmega} and \eqref{AsymptoticO}.
    
    Finally, replacing $\phi$ by $e_\Omega\phi$ with $\phi\in H^1(\Omega)$, we get for all $x\in\Ob$
    \begin{equation*}
        h(x)=-e^{-Md(x,\Sigma)}
        (\beta-i\alpha\cdot\nabla)(V_0\phi)(x).
    \end{equation*}
    From the regularizing property $\D^{-1}\in\op(H^1(\Omega),H^2(\Omega))$ (see \cite[Theorem 3.2]{benhellalPoincareSteklovMap2024}), we deduce the mapping property $V_0\in\op(H^1(\Omega),H^2(\Ob))$. 
    Together with Lemma \ref{ExponentialEstimate}, this yields
    \begin{align*}
        \norm{h}_{L^2(\Ob)}
        &\lesssim\frac{1}{\sqrt{M}}
        \norm{(\beta-i\alpha\cdot\nabla)V_0\phi}_{H^1(\Ob)}\\
        &\lesssim\frac{1}{\sqrt{M}}
        \norm{\phi}_{H^1(\Omega)}.
    \end{align*}
    Lemma \ref{TransmissionEstimate} yields \eqref{AsymptoticOmegaSobolev} and \eqref{AsymptoticOSobolev}.
\end{proof}

We can finally provide the complete asymptotic description of $H(M)^{-1}$. Lemma \ref{ExponentialEstimate}, together with the mapping property of $V_0$, implies that
\begin{equation}\label{AsymptoticProfile}
    V_M=O\left(\frac{1}{\sqrt{M}}\right)
\end{equation}
in $\op(L^2(\Omega),L^2(\Ob))$.
Together with \eqref{AsymptoticOmega} and \eqref{AsymptoticO}, this yields the following corollary.

\begin{corollary}\label{Asymptotic}
    In $\op(L^2(\R^3))$
    \begin{equation*}
        H(M)^{-1}=e_\Omega\D^{-1} r_\Omega+O\left(\frac{1}{\sqrt{M}}\right).
    \end{equation*}
\end{corollary}

We wish to conclude this subsection by showing that this convergence rate is sharp.
The key ingredient is a refinement of \eqref{ExponentialEstimate}, proved in appendix \ref{MultiplicationEstimates}.

\begin{lemma}\label{ExponentialEstimateImproved}
    For $s=1,2$, $M$ large enough, and $f\in H^s(\Ob)$
    \begin{equation*}
        \abs{\norm{e^{-Md(x,\Sigma)}f }_{L^2(\Ob)}^2-\frac{1}{2M}\norm{f}_{L^2(\Sigma)}^2}\lesssim\frac{1}{M^{1+s/2}}\norm{f}_{ H^s(\Ob)}^2.
    \end{equation*}
\end{lemma}

Thanks to the mapping and trace properties of $V_0$, the application of Lemma \ref{ExponentialEstimateImproved} with $s=1$ and $f=V_0\phi$ yields, for $M$ large enough
\begin{equation}\label{AsymptoticProfileSharp}
    \abs{ \norm{V_M\phi}_{L^2(\Ob)}^2-\frac{1}{2M}\norm{\D^{-1}\phi}_{L^2(\Sigma)}^2}\lesssim\frac{1}{M^{3/2}}\norm{\phi}_{L^2(\Omega)}^2.
\end{equation}
In particular, the $O(M^{-1/2})$ convergence rate in Corollary \ref{Asymptotic} is sharp in view of \eqref{AsymptoticO} and \eqref{AsymptoticProfileSharp}, since we cannot have $(\D^{-1}\phi)_{\vert\Sigma}=0$ for all $\phi\in L^2(\Omega)$. 
We point out that the $O(M^{-1})$ estimate stated in \cite{benhellalPoincareSteklovMap2024} cannot hold in $\op(L^2(\R^3))$ : according to the authors, a correction is forthcoming. 

\subsection{Second-order asymptotic}
\subsubsection{Formal determination of the sub-principal term} 

We continue the formal discussion of the previous subsection. 
By Theorem \ref{Asymptotics}, after subtracting the leading boundary layer profile, the correction in $\Ob$ is of order $1/M$. 
Matching the traces therefore suggests a correction of the same order in $\Omega$. 
This leads to the ansatz
\begin{equation}\label{ANSATZ1}
    \left\{
    \begin{array}{ll}
        \psi_M(x)\simeq\psi(x)+\dfrac{u(x)}{M}
        &\mbox{ for } x\in\Omega\\
        
        \psi_M(x)\simeq e^{-M\delta(x)}v_0(x)
        +\dfrac{w(x,M\delta(x))}{M}
        &\mbox{ for } x\in\Ob\cap\T
    \end{array}
    \right.
\end{equation}
where $v_0=V_0r_\Omega\phi$ and we assume that the profile $w(x,t)$ and its derivatives have limits as $t\to+\infty$ as before. 

For $x\in\Omega$, since $(\beta-i\alpha\cdot\nabla)\psi_M(x)=\phi(x)$ and $(\beta-i\alpha\cdot\nabla)\psi(x)=\phi(x)$, \eqref{ANSATZ1} yields 
\begin{equation}\label{uPDE}
    (\beta-i\alpha\cdot\nabla)u(x)\simeq 0.
\end{equation}
For $x\in\Ob\cap\T$, \eqref{MainEquationO} and \eqref{ANSATZ1} yield
\begin{align*}
    \phi(x)&\simeq e^{-M\delta(x)}(\beta-i\alpha\cdot\nabla)v_0(x)\\
    &+\frac{1}{M}(\beta-i\alpha\cdot\nabla_x) w(x,M\delta(x))+\beta w(x,M\delta(x))-i\alpha\cdot\nabla\delta(x)\partial_t w(x,M\delta(x)).
\end{align*}
Multiplying by $B(x)\beta$ and retaining only the leading-order terms we get
\begin{align*}
    \partial_t w(x,M\delta(x))+B(x) w(x,M\delta(x))\simeq B(x)(\beta\phi(x)-e^{-M\delta(x)}(I_4-i\beta\alpha\cdot\nabla)v_0 (x)).
\end{align*}
In view of Duhamel's formula, a natural candidate for the profile $w$ is 
\[ w(x,t)=e^{-tB(x)}\left( w(x,0)+\int_0^te^{\tau B(x)}B(x)(\beta\phi(x)-e^{-\tau}(I_4-i\beta\alpha\cdot\nabla)v_0 (x)) d\tau\right).\]
Projecting onto the eigenspaces of $B(x)$, we obtain the following simplifications. First
\begin{align*}
     Q^-(x) w(x,t)&=e^t Q^-(x)\left( w(x,0)-\int_0^te^{-\tau}(\beta\phi(x)-e^{-\tau}(I_4-i\beta\alpha\cdot\nabla) v_0 (x)) d\tau\right)\\
    &=e^t Q^-(x)\left( w(x,0)+(e^{-t}-1)\beta\phi(x)+\frac{1-e^{-2t}}{2}(I_4-i\beta\alpha\cdot\nabla) v_0 (x)\right).
\end{align*}
Since $ w(x,t)$ converges as $t\to+\infty$, we must have
\[ Q^-(x) w(x,t)= Q^-(x)\left(\beta\phi(x)-\frac{e^{-t}}{2}(I_4-i\beta\alpha\cdot\nabla)v_0 (x)\right).\]
Second
\begin{align*}
     Q^+(x) w(x,t)&=e^{-t} Q^+(x)\left( w(x,0)+\int_0^te^\tau(\beta\phi(x)-e^{-\tau}(I_4-i\beta\alpha\cdot\nabla)v_0 (x)) d\tau\right)\\
    &=e^{-t} Q^+(x)\left( w(x,0)+(e^t-1)\beta\phi(x)-t(I_4-i\beta\alpha\cdot\nabla) v_0 (x)\right).
\end{align*}
Combining the two projections and using $Q^-(x)v_0(x)=0$, we obtain
\begin{equation}\label{vTildeLayer}
     w(x,t)=\beta\phi(x)+e^{-t}p(x)+te^{-t}q(x)
\end{equation}
with
\begin{equation*}
    \left\{
    \begin{array}{ll}
        p(x):= Q^+(x)( w(x,0)-\beta\phi(x))-\dfrac{1}{2} Q^-(x)\beta(-i\alpha\cdot\nabla)v_0 (x)\\
        q(x):=-v_0(x)-Q^+(x)\beta(-i\alpha\cdot\nabla)v_0 (x)
    \end{array}.
    \right.
\end{equation*}
Evaluating the ansatz \eqref{ANSATZ1} and the profile \eqref{vTildeLayer} on $\Sigma$ gives, for all $s\in\Sigma$
\begin{equation*}
    \left\{
    \begin{array}{ll}
        u(s)= w(s,0)\\
         w(s,0)=\beta\phi(s)+P^+(s)( w(s,0)-\beta\phi(s))-\dfrac{1}{2}P^-(s)\beta(-i\alpha\cdot\nabla)v_0 (s)
    \end{array}.
    \right.
\end{equation*}
This yields
\begin{equation}\label{uBoundary}
    P^-(s)u(s)=P^-(s)\beta\left(\phi(s)-\frac{1}{2}(-i\alpha\cdot\nabla)v_0 (s)\right).
\end{equation}

\subsubsection{Estimate} 
The formal derivation above applies to source terms $\phi$ defined on the whole space but requires some care since it involves $\phi(s)$ for $s\in\Sigma$. 
In the remainder of this section, and for the sake of clarity, we restrict our attention to $\psi_{M\vert\Omega}$ for source terms supported in $\Omega$. In particular, we will take $\phi(s)=0$ in \eqref{uBoundary}.
This setting is sufficient for our purposes.

Let us provide a rigorous counterpart of the formal solution $u$ given by \eqref{uPDE} and \eqref{uBoundary}. 
We pick a right inverse of the trace $\E_\Omega$ which is bounded from $H^{s-1/2}(\Sigma)$ to $H^s(\Omega)$ for $s\in\N^*$ and define the lift operator
\begin{equation*}
    \lift:=\E_\Omega-\D^{-1}(\beta-i\alpha\cdot\nabla)\E_\Omega.
\end{equation*}
By construction, for all $\gamma\in H^{1/2}(\Sigma)$ 
$$\left\{
\begin{array}{ll}
    (\beta-i\alpha\cdot\nabla)(\lift\gamma)=0 &\mbox{ on } \Omega\\
    P^-\lift\gamma=P^-\gamma &\mbox{ on } \Sigma
\end{array}.
\right.$$
For $\phi\in H^1(\Omega)$, the mapping property of $V_0$ allows us to define 
\begin{equation}\label{UDefinition}
    U\phi:=-\frac{1}{2}\lift\beta((-i\alpha\cdot\nabla)V_0\phi).
\end{equation}

The accuracy of the approximation depends on the regularity of the source, as shown by the following result.

\begin{theorem}\label{RefinedAsymptotic}
    For $s=1,2$ one has, in $\op(H^s(\Omega),L^2(\Omega))$
    \begin{equation*}
        r_\Omega H(M)^{-1}e_\Omega=\D^{-1}+\frac{U}{M}+O\left(\frac{1}{M^{1+s/2}}\right).
    \end{equation*}
\end{theorem}

\begin{proof}
    Let $\phi\in H^1(\Omega)$. We define $w_0,w_1\in H^1(\Ob)$ by
    \begin{equation*}
        \left\{
            \begin{array}{ll}
                w_0(x):=\chi(x)\left( Q^+(x)\E_\Ob(U\phi)(x)-\dfrac{1}{2} Q^-(x)\beta(-i\alpha\cdot\nabla)(V_0\phi)(x)\right)\\
                w_1(x):=-\chi(x)((V_0\phi)(x)+Q^+(x)\beta(-i\alpha\cdot\nabla)(V_0\phi)(x))
            \end{array}
        \right.
    \end{equation*}
    for $x\in\Ob\cap\T$ and extended by zero. 
    For $x\in\Ob$, we set
    \begin{equation*}
        (W_M\phi)(x):=e^{-Md(x,\Sigma)}w_0(x)+Md(x,\Sigma)e^{-Md(x,\Sigma)}w_1(x).
    \end{equation*}
    Set
    \begin{equation*}
        \left\{
            \begin{array}{ll}
                f:=\left( r_\Omega H(M)^{-1}e_\Omega-\D^{-1}-\dfrac{U}{M}\right)\phi\\
                g:=\left( r_\Ob H(M)^{-1}e_\Omega-V_M-\dfrac{W_M}{M}\right)\phi
            \end{array}.
        \right.
    \end{equation*}
    Clearly $(\beta-i\alpha\cdot\nabla)f=0$. 
    Also $W_M\phi\in H^1(\Ob)$ and 
    \begin{align*}
        (W_M\phi)_{\vert\Sigma}&=w_{0\vert\Sigma}\\
        &=P^+(U\phi)_{\vert\Sigma}-\frac{1}{2}P^-(\beta(-i\alpha\cdot\nabla)(V_0\phi))_{\vert\Sigma}\\
        &=P^+(U\phi)_{\vert\Sigma}+P^-(U\phi)_{\vert\Sigma}\\
        &=(U\phi)_{\vert\Sigma}.
    \end{align*}
    In particular $f_{\vert\Sigma}=g_{\vert\Sigma}$. 
    Finally, set $h:=((1+M)\beta-i\alpha\cdot\nabla)g$. 
    In $\Ob\cap\T$, as in the proof of Theorem \ref{Asymptotics} one has 
    \begin{align*}
        &((1+M)\beta-i\alpha\cdot\nabla)W_M\phi\\
        &=e^{-M\delta}(\beta-i\alpha\cdot\nabla)w_0+2Me^{-M\delta}\beta Q^-w_0\\
        &+M\left((1+M)\delta e^{-M\delta}\beta w_1-ie^{-M\delta}(\alpha\cdot\nabla\delta)w_1+iM\delta e^{-M\delta}(\alpha\cdot\nabla\delta) w_1-i\delta e^{-M\delta}(\alpha\cdot\nabla)w_1\right)\\
        &=e^{-M\delta}(\beta-i\alpha\cdot\nabla)w_0+2Me^{-M\delta}\beta Q^-w_0\\
        &+M\delta e^{-M\delta}(\beta-i\alpha\cdot\nabla)w_1+Me^{-M\delta}\beta Bw_1+2M^2\delta e^{-M\delta}\beta Q^-w_1
    \end{align*}
    which, replacing $Q^-w_0$, $Bw_1$ and $Q^-w_1$ by their values, yields
    \begin{align*}
        &((1+M)\beta-i\alpha\cdot\nabla)W_M\phi\\
        &=e^{-M\delta }(\beta-i\alpha\cdot\nabla)w_0 -Me^{-M\delta }\chi \beta Q^- \beta(-i\alpha\cdot\nabla)V_0\phi \\
        &+M\delta e^{-M\delta }(\beta-i\alpha\cdot\nabla)w_1-Me^{-M\delta }\chi\beta V_0\phi-Me^{-M\delta }\chi \beta Q^+ \beta(-i\alpha\cdot\nabla)V_0\phi \\
        &=e^{-M\delta }(\beta-i\alpha\cdot\nabla)w_0 +M\delta e^{-M\delta }(\beta-i\alpha\cdot\nabla)w_1-Me^{-M\delta }\chi (\beta-i\alpha\cdot\nabla)V_0\phi.
    \end{align*}
    Using the PDE on $V_M\phi$, we conclude that, for all $x\in\Ob$
    \begin{align*}
        h(x)&=-\frac{1}{M}(e^{-Md(x,\Sigma)}(\beta-i\alpha\cdot\nabla)w_0(x)+Md(x,\Sigma)e^{-Md(x,\Sigma)}(\beta-i\alpha\cdot\nabla)w_1(x))\\
        &+e^{-Md(x,\Sigma)}(\chi(x)-1)(\beta-i\alpha\cdot\nabla)(V_0\phi)(x).
    \end{align*}
    Thanks to the choice of $\chi$, there exists a constant $c>0$ such that for all $M\geq 0$
    \begin{equation*}
        \sup_{x\in\Ob}\abs{(\chi(x)-1)e^{-Md(x,\Sigma)}}\lesssim e^{-cM}.
    \end{equation*}
    Moreover, since $t\mapsto te^{-t}$ is bounded, we conclude
    \begin{equation*}
        \norm{h}_{L^2(\Ob)}
        \lesssim\frac{1}{M}
        \left(\norm{w_0}_{H^1(\Ob)}
        +\norm{w_1}_{H^1(\Ob)}\right)
        +e^{-cM}\norm{V_0\phi}_{H^1(\Ob)}.
    \end{equation*}
    It is clear that $\lift\in\op(H^{1/2}(\Sigma),H^1(\Omega))$, and hence $U\in\op(H^1(\Omega))$.
    We therefore obtain 
    \begin{equation*}
        \norm{w_0}_{H^1(\Ob)}
        +\norm{w_1}_{H^1(\Ob)}
        \lesssim\norm{\phi}_{H^1(\Omega)}.
    \end{equation*}
    Thus, for $M$ large enough,
    \begin{equation*}
        \norm{h}_{L^2(\Ob)}
        \lesssim\frac{1}{M}\norm{\phi}_{H^1(\Omega)}.
    \end{equation*}
    Lemma \ref{TransmissionEstimate} yields the case $s=1$.

    From the regularizing property $\D^{-1}\in\op(H^2(\Omega),H^3(\Omega))$ (again see \cite[Theorem 3.2]{benhellalPoincareSteklovMap2024}) we deduce the mapping property $V_0\in\op(H^2(\Omega),H^3(\Ob))$.
    Also, $\lift\in\op(H^{3/2}(\Sigma),H^2(\Omega))$, and hence $U\in\op(H^2(\Omega))$.
    This means that, if $\phi\in H^2(\Omega)$ then $w_0,w_1\in H^2(\Ob)$ and
    \begin{equation*}
        \norm{w_0}_{H^2(\Ob)}
        +\norm{w_1}_{H^2(\Ob)}
        \lesssim\norm{\phi}_{H^2(\Omega)}.
    \end{equation*}
    Since $t\mapsto te^{-t/2}$ is bounded, Lemma \ref{ExponentialEstimate} yields
    \begin{align*}
        \norm{h}_{L^2(\Ob)}&\lesssim\frac{1}{M^{3/2}}\left(\norm{(\beta-i\alpha\cdot\nabla)w_0}_{H^1(\Ob)}+\norm{(\beta-i\alpha\cdot\nabla )w_1}_{H^1(\Ob)}\right)+e^{-cM}\norm{V_0\phi}_{H^1(\Ob)}\\
        &\lesssim\frac{1}{M^{3/2}}
        \norm{\phi}_{H^2(\Omega)}.
    \end{align*}
    Lemma \ref{TransmissionEstimate} concludes the proof.
\end{proof}

The definition of $U$ (see \eqref{UDefinition}) involves the extension operators $\E_\Omega$ and $\E_\Ob$, through $\lift$ and $V_0$, respectively. 
The following proposition provides an alternative characterization of $U$ which, in particular, removes the explicit dependence on the exterior extension $\E_\Ob$.

\begin{proposition}\label{BoundaryDirac}
    For all $\phi\in H^1(\Omega)$ 
    \begin{equation*}
        U\phi=-\frac{1}{2}\lift\beta T(\D^{-1}\phi)_{\vert\Sigma}
    \end{equation*}
    where $T:=-i\beta\gamma_5\alpha\cdot(n\times\nabla^\Sigma)$.
\end{proposition}

\begin{proof}
    First, notice that if $\gamma\in H^{1/2}(\Sigma)$ satisfies $P^-\gamma=0$ then $\lift\gamma=0$. 
    Indeed, in that case $\lift\gamma\in\ker(\D)$ but $0\not\in\spec(\D)$.
    Therefore, we only need to prove that 
    \begin{equation}\label{Goal}
        P^-(\beta(-i\alpha\cdot\nabla)(V_0\phi))_{\vert\Sigma}=P^-\beta T(\D^{-1}\phi)_{\vert\Sigma}.
    \end{equation}
    Let $x\in\Ob\cap\T$. We write $(V_0\phi)(x)=Q^+(x)f(x)$ with $f:=\chi_{\vert\Ob}\E_\Ob(\D^{-1}\phi)_{\vert\Sigma}$. 
    Using the Leibniz formula and the anti-commutation formulas we get
    \begin{align*}
        (-i\alpha\cdot\nabla)(V_0\phi)(x)&=\frac{1}{2}(-i\alpha\cdot\nabla)f(x)+\frac{1}{2}\Delta \delta(x)\beta f(x)+\frac{1}{2}\beta\sum_{j=1}^3\partial_j\delta(x)\partial_jf(x)\\
        &+\frac{1}{2}\beta\sum_{1\leq j<k\leq 3}\alpha_j\alpha_k\left(\partial_k\delta(x)\partial_jf(x)-\partial_j\delta(x)\partial_kf(x)\right)
    \end{align*}
    Moreover
    \begin{equation*}
        \beta\sum_{1\leq j<k\leq 3}\alpha_j\alpha_k\left( n_k\left(\partial_jf\right)_{\vert\Sigma}-n_j\left(\partial_kf\right)_{\vert\Sigma}\right)=Tf_{\vert\Sigma}
    \end{equation*}
    since the cross product with the normal eliminates the normal derivative.
    Using that $P^-f=0$ on $\Sigma$, we deduce
    \begin{equation}\label{AfterLeibniz}
        P^-(\beta(-i\alpha\cdot\nabla)(V_0\phi))_{\vert\Sigma}=\frac{1}{2}P^-(\beta(-i\alpha\cdot\nabla)f)_{\vert\Sigma}+\frac{1}{2}P^-\sum_{j=1}^3n_j\left(\partial_jf\right)_{\vert\Sigma}+\frac{1}{2}P^-\beta Tf_{\vert\Sigma}.
    \end{equation}
    Expanding the product with $P^-$ and using the anti-commutation formulas, we also get
    \begin{align*}
        P^-(\beta(-i\alpha\cdot\nabla)f)_{\vert\Sigma}&=\frac{1}{2}(\beta(-i\alpha\cdot\nabla)f)_{\vert\Sigma}-\frac{1}{2}\sum_{j=1}^3n_j\left(\partial_jf\right)_{\vert\Sigma}+\frac{1}{2} \beta Tf_{\vert\Sigma}
    \end{align*}
    which, multiplying by $P^-$, yields
    \begin{equation}\label{AfterP}
        P^-(\beta(-i\alpha\cdot\nabla)f)_{\vert\Sigma}=-P^-\sum_{j=1}^3n_j\left(\partial_jf\right)_{\vert\Sigma}
        + P^- \beta T f_{\vert\Sigma}.
    \end{equation}
    Substituting \eqref{AfterP} in \eqref{AfterLeibniz} and using that $f_{\vert\Sigma}=(\D^{-1}\phi)_{\vert\Sigma}$ we get \eqref{Goal}.
\end{proof}

\begin{remark}
    As shown at the beginning of the proof, $\lift\gamma$ only depends on $P^-\gamma$. 
    In particular, $\lift$ is independent of the choice of the extension operator $\E_\Omega$. 
    Together with Proposition \ref{BoundaryDirac}, this shows that $U$ is independent of the choices of both $\E_\Omega$ and $\E_\Ob$, and is therefore intrinsically defined. 
\end{remark}

\begin{remark}
    If $\Sigma$ is flat or spherical, the tangential operator $T$ is related to a Dirac operator on $\Sigma$.
    It should be possible, using \cite{moroianuDiracOperatorsHypersurfaces2020}, to provide a geometric interpretation of $T$ in terms of the intrinsic Dirac operator on $\Sigma$.
\end{remark}

\begin{remark}
    The strategy should adapt to obtain a resolvent expansion at any order: one first derives the corresponding boundary layer profiles formally and then obtains quantitative estimates using Lemma \ref{TransmissionEstimate}.
\end{remark}

\section{Resonance asymptotics}

In this section, we consider the situation where $\Omega$ is the exterior of a general obstacle, that is, we only assume $\Ob$ to be bounded. 
In this context, one has $\spec(H(M))=\spec(\D)=\sigma_0$. 
We aim to prove that the resonances of $\D$ arise as limits of resonances of $H(M)$ as $M\to+\infty$, and to provide an associated asymptotic expansion.
We recall that resonances can be globally defined as poles of an appropriate meromorphic continuation of the resolvent to a Riemann surface; see \cite{sjostrandComplexScalingDistribution1991,dumantAbsenceRealResonances2025}.
To study their asymptotic behaviour by spectral methods, we use their characterization as discrete eigenvalues of analytically distorted operators, following the analytic distortion framework of Hunziker \cite{hunzikerDistortionAnalyticityMolecular1986}.
For the Dirac operators considered here, we use the construction developed in \cite{dumantDiracResonancesNonselfadjoint2026}.

\subsection{Distorted operators}

We consider $F\in C^\infty(\R^3,\R^3)$ satisfying
\begin{equation*}
    F(x)=\left\{
        \begin{array}{ll}
            x &\mbox{ for } \abs{x}\gg 1,\\
            0 &\mbox{ for } x \mbox{ in a neighborhood of } \Ob.
        \end{array}
    \right.
\end{equation*}

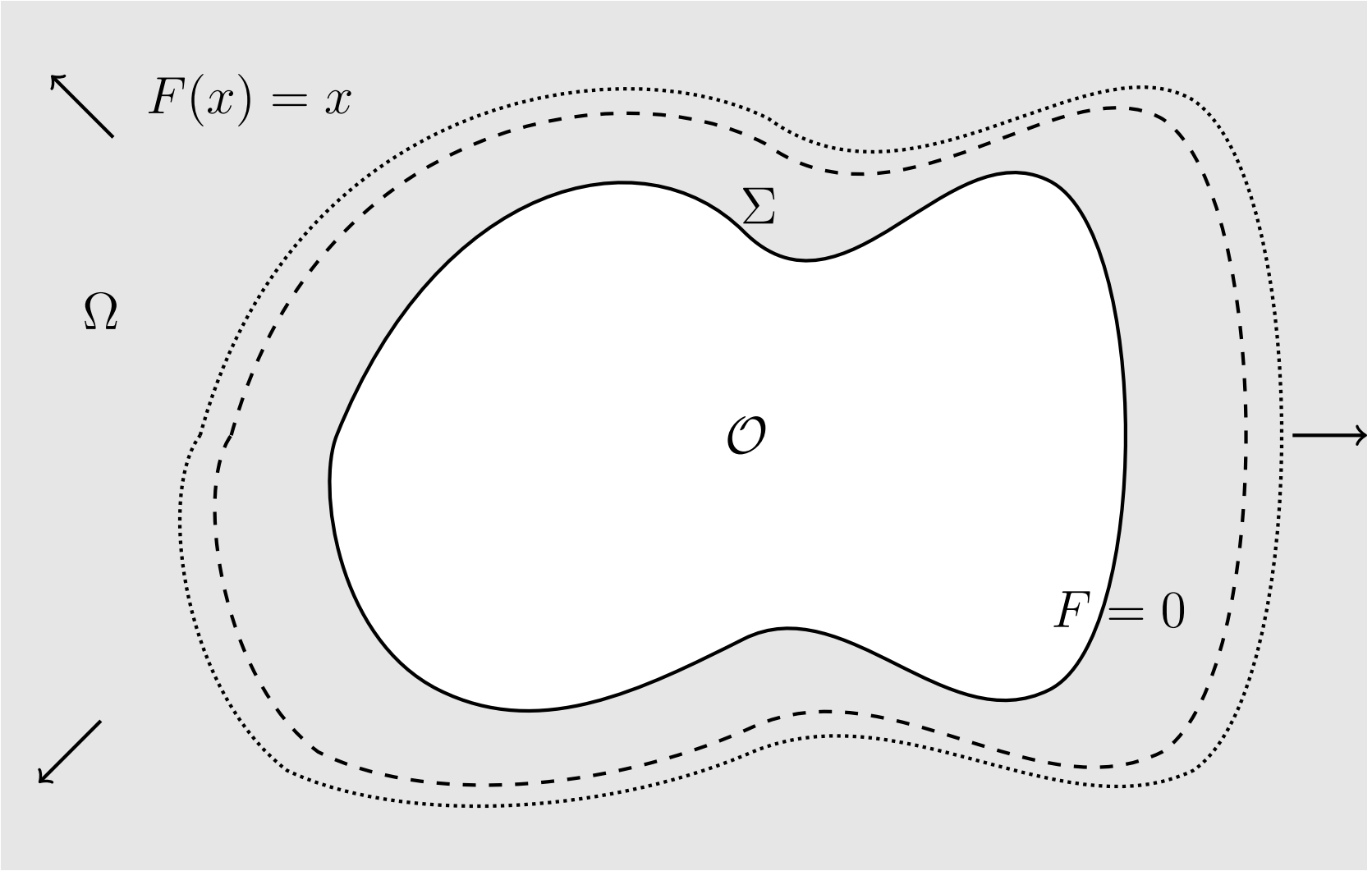
\begin{figure}[htbp]
    \centering
    \begin{tikzpicture}

        \fill[gray!20] (-2,-3.5) rectangle (9,3.5);

        \begin{scope}[shift={(0.7,0)}, scale=0.82]

            \fill[white]
              (0,0)
              .. controls (1,2.5) and (3,3) .. (4,2)
              .. controls (5,1) and (6,3) .. (7,2.5)
              .. controls (8,2) and (8,-2) .. (7,-2.5)
              .. controls (6,-3) and (5,-1.5) .. (4,-2)
              .. controls (3,-2.5) and (2,-3) .. (1,-2.5)
              .. controls (0,-2) and (-0.2,-0.5) .. (0,0);

            \draw[thick]
              (0,0)
              .. controls (1,2.5) and (3,3) .. (4,2)
              .. controls (5,1) and (6,3) .. (7,2.5)
              .. controls (8,2) and (8,-2) .. (7,-2.5)
              .. controls (6,-3) and (5,-1.5) .. (4,-2)
              .. controls (3,-2.5) and (2,-3) .. (1,-2.5)
              .. controls (0,-2) and (-0.2,-0.5) .. (0,0);

        \end{scope}

        \draw[dashed, thick]
          (-0.15,0)
          .. controls (0.55,2.55) and (3.0,2.95) .. (4.15,2.35)
          .. controls (5.25,1.55) and (6.55,3.0) .. (7.35,2.55)
          .. controls (8.25,1.95) and (8.25,-1.95) .. (7.35,-2.55)
          .. controls (6.35,-3.05) and (5.15,-1.85) .. (4.05,-2.35)
          .. controls (2.95,-2.85) and (1.45,-3.0) .. (0.55,-2.55)
          .. controls (-0.25,-1.95) and (-0.45,-0.4) .. (-0.15,0);

        \draw[->, thick] (-1.1,2.4) -- (-1.6,2.9);
        \draw[->, thick] (-1.2,-2.3) -- (-1.7,-2.8);
        \draw[->, thick] (8.4,0) -- (9.0,0);

        \node at (4,0) {$\Ob$};
        \node at (-1.2,1) {$\Omega$};
        \node at (4.1,1.85) {$\Sigma$};
        \node at (0,2.7) {$F(x)=x$};
        \node at (7,-1.4) {$F=0$};

        \draw[densely dotted, thick]
        (-0.40,0)
        .. controls (0.35,2.75) and (3.0,3.15) .. (4.18,2.55)
        .. controls (5.35,1.70) and (6.75,3.20) .. (7.60,2.70)
        .. controls (8.55,2.05) and (8.55,-2.05) .. (7.60,-2.70)
        .. controls (6.55,-3.20) and (5.25,-2.05) .. (4.05,-2.55)
        .. controls (2.90,-3.05) and (1.25,-3.15) .. (0.30,-2.70)
        .. controls (-0.55,-2.05) and (-0.75,-0.45) .. (-0.40,0); 
    \end{tikzpicture}
    \caption{Geometry of the analytic distortion.}
    \label{DistortionGeometry}
\end{figure}

For $\mu\in\R$ such that $\abs{\mu}<\norm{\nabla F}_{L^\infty(\R^3)}^{-1}$, we can conjugate $\nabla$ by the unitary transformation induced by the change of variables $x\mapsto x+\mu F(x)$.
The resulting expression admits an analytic extension to $\mu\in\C$ with $\abs{\mu}<\norm{\nabla F}_{L^\infty(\R^3)}^{-1}$, given by
\begin{equation}\label{DistortedGradient}
    \nabla_\mu:=J_\mu(\nabla+a_\mu),
\end{equation}
where $J_\mu(x)=\left((I_3+\mu\nabla F(x))^{-1}\right)^\top$ and $a_\mu\in C^\infty_c(\R^3,\C^3)$ satisfy $a_\mu=0$ in $\set{F=0}$.

Then we set 
\begin{equation}\label{DistortedOperators}
    \left\{
    \begin{array}{ll}
        H_\mu(M):=\beta-i\alpha\cdot\nabla_\mu+M\indic_\Ob\beta &\mbox{ with domain } H^1(\R^3)\\
        
        \D_\mu:=\beta-i\alpha\cdot\nabla_\mu &\mbox{ with domain } \MIT(\Omega)
    \end{array}.
    \right.
\end{equation}
The spectrum of these operators is discrete outside 
\begin{equation*}
    \sigma_\mu := \set{ z \in \C, (1+\mu)^2 (z^2-1) \in [0,+\infty) }. 
\end{equation*}
More precisely, the reference operators and their distorted versions have the same spectra in the connected component of the complement of $\sigma_\mu\cup\sigma_0$ containing $0$ which we denote $\mathcal{C}$.
We conclude that if $z\in\mathcal{C}$ then $z\not\in \spec(H_\mu(M))\cup\spec(\D_\mu)$. 
Moreover for $\chi\in C^1_c(\R^3)$ supported in $\set{ F=0}$ one has 
\begin{equation}\label{LocalizedResolvent}
    \left\{
    \begin{array}{ll}
        \chi(H_\mu(M)-z)^{-1}\chi=\chi(H(M)-z)^{-1}\chi\\
        
        \chi_{\vert\Omega}(\D_\mu-z)^{-1}\chi_{\vert\Omega}=\chi_{\vert\Omega}(\D-z)^{-1}\chi_{\vert\Omega}
    \end{array}.
    \right.
\end{equation}
Lastly, we will frequently use that $H_\mu(M)^*=H_{\overline{\mu}}(M)$ and $(\D_\mu)^*=\D_{\overline{\mu}}$.

To conclude this subsection, we need to extend the elliptic regularity of the MIT resolvent to the distorted MIT resolvent. This result is proven in appendix \ref{DistortedEllipticRegularityAppendix}.

\begin{proposition}\label{DistortedEllipticRegularity}
    If $z\in\C\setminus\spec(\D_\mu)$ then $(\D_\mu-z)^{-1}$ is bounded from $H^1(\Omega)$ to $H^2(\Omega)$. 
\end{proposition}

\subsection{Distorted resolvent asymptotics}

In the following lemma, we derive asymptotic expansions of
\begin{equation*}
    R_\mu(M):=H_\mu(M)^{-1}-e_\Omega\D_\mu^{-1}r_\Omega.
\end{equation*}
The proof relies on the fact that $R_\mu(M)$ can be localized in the region where the distortion is trivial so that we can use the results of the previous section. Although a resolvent is non-local, this is possible since $H_\mu(M)$ and $\D_\mu$ coincide away from $\Ob$.

\begin{lemma}
    One has 
    \begin{equation}\label{AsymptoticDistorted}
        R_\mu(M)=O\left(\frac{1}{\sqrt{M}}\right) \mbox{ in } \op(L^2(\R^3)),
    \end{equation}
    \begin{equation}\label{DistortedAsymptoticO}
        r_\Ob R_\mu(M) e_\Omega=V_M K_\mu +O\left(\frac{1}{M^{3/2}}\right) \mbox{ in } \op(H^1(\Omega),L^2(\Ob)),
    \end{equation}
    \begin{equation}\label{DistortedAsymptoticSobolev}
        r_\Omega R_\mu(M)e_\Omega=\frac{K_{\overline{\mu}}^* U K_\mu}{M}+O\left(\frac{1}{M^2}\right) \mbox{ in } \op(H^2(\Omega),L^2(\Omega))
    \end{equation}
    with $K_\mu:=\chi_{\vert\Omega}-i\alpha\cdot(\nabla\chi_{\vert\Omega})\D_\mu^{-1}$ where $\chi\in C^\infty_c(\R^3,\R)$ is supported in $\set{ F=0}$ and satisfies $\chi=1$ on a neighborhood of $\Ob$. 
\end{lemma}

\begin{proof}
    The operator $r_\Omega(1-\chi)R_\mu(M)$ maps $L^2(\R^3)$ into $\MIT(\Omega)$ and 
    \begin{align*}
        \D_\mu r_\Omega(1-\chi)R_\mu(M)&=r_\Omega H_\mu(M)(1-\chi)H_\mu(M)^{-1}-\D_\mu(1-\chi_{\vert\Omega})\D_\mu^{-1}r_\Omega\\
        &=ir_\Omega\alpha\cdot(J_\mu\nabla\chi)H_\mu(M)^{-1}-i\alpha\cdot(J_\mu\nabla\chi_{\vert\Omega})\D_\mu^{-1}r_\Omega\\
        &=ir_\Omega\alpha\cdot(\nabla\chi)R_\mu(M)
    \end{align*}
    where we used that $J_\mu=I_3$ in $\set{ F=0}$. We deduce 
    \begin{equation*}
        (1-\chi)R_\mu(M)=ie_\Omega\D_\mu^{-1}r_\Omega\alpha\cdot(\nabla\chi)R_\mu(M)
    \end{equation*}
    and finally 
    \begin{equation}\label{LeftLocalization}
        R_\mu(M)=(\chi+ie_\Omega\D_\mu^{-1}r_\Omega\alpha\cdot(\nabla\chi))R_\mu(M).
    \end{equation}
    Taking the adjoint of \eqref{LeftLocalization} we find
    \begin{equation}\label{RightLocalization}
        R_{\overline{\mu}}(M)=R_{\overline{\mu}}(M)(\chi-i\alpha\cdot(\nabla\chi)e_\Omega(\D_{\overline{\mu}})^{-1}r_\Omega).
    \end{equation}
    Changing $\mu$ by $\overline{\mu}$ in \eqref{RightLocalization} and substituting in \eqref{LeftLocalization} we get
    \begin{equation}\label{Localization}
        R_\mu(M)=(\chi+ie_\Omega\D_\mu^{-1}r_\Omega\alpha\cdot(\nabla\chi))R_\mu(M)(\chi-i\alpha\cdot(\nabla\chi)e_\Omega\D_\mu^{-1}r_\Omega).
    \end{equation}
    Moreover $R_\mu(M)$ being localized in $\set{ F=0}$ in the r.h.s of \eqref{Localization}, it can be replaced (see \eqref{LocalizedResolvent}) by 
    \begin{equation*}
        R_0(M)=H(M)^{-1}-e_\Omega\D^{-1}r_\Omega.
    \end{equation*}
    We then deduce \eqref{AsymptoticDistorted} thanks to Corollary \ref{Asymptotic}. Moreover
    \begin{equation*}
        r_\Ob R_\mu(M)e_\Omega=r_\Ob R_0(M)e_\Omega K_\mu
    \end{equation*}
    and $K_\mu$ is bounded from $H^1(\Omega)$ into itself, therefore \eqref{AsymptoticOSobolev} yields \eqref{DistortedAsymptoticO}. Lastly 
    \begin{equation*}
        r_\Omega R_\mu(M) e_\Omega = K_{\overline{\mu}}^* r_\Omega R_0(M) e_\Omega K_\mu
    \end{equation*}
    and $K_\mu$ is bounded from $H^2(\Omega)$ into itself (see Proposition \ref{DistortedEllipticRegularity}), therefore \eqref{DistortedAsymptoticSobolev} is obtained from Theorem \ref{RefinedAsymptotic}.
\end{proof}

We now extend the asymptotic information at $z=0$ to the resolvents at $z\not=0$.

\begin{proposition}\label{SpectrumNearTarget}
    Let $\mathcal{K}$ be a compact set of $\C\setminus\spec(\D_\mu)$. 
    For $M$ large enough, if $z\in\mathcal{K}$ then $z\not\in\spec(H_\mu(M))$ and
    \begin{equation}\label{Crucial}
        (H_\mu(M)-z)^{-1}=e_\Omega(\D_\mu-z)^{-1}r_\Omega+S(z)\sum_{n=1}^{+\infty}z^{n-1}(R_\mu(M)S(z))^n
    \end{equation}
    where $S(z):=1+ze_\Omega(\D_\mu-z)^{-1}r_\Omega$.
\end{proposition}

\begin{proof}
    The case $z=0$ being clear, we may assume that $z\neq 0$. 
    First $H_\mu(M)-z$ is invertible if and only if $H_\mu(M)^{-1}-\dfrac{1}{z}$ is invertible and in that case 
    \begin{equation}\label{HInverse}
        \left( H_\mu(M)^{-1}-\dfrac{1}{z}\right)^{-1}=-z(1+z(H_\mu(M)-z)^{-1}).
    \end{equation}
    Moreover if $z\not\in\spec(\D_\mu)$ then $e_\Omega\D_\mu^{-1}r_\Omega-\dfrac{1}{z}$ is invertible and
    \begin{equation}\label{MITInverse}
        \left( e_\Omega\D_\mu^{-1}r_\Omega-\dfrac{1}{z}\right)^{-1}=-zS(z).
    \end{equation}
    From $H_\mu(M)^{-1}=e_\Omega\D_\mu^{-1}r_\Omega+R_\mu(M)$ we get
    \begin{equation*}
        H_\mu(M)^{-1}-\frac{1}{z}=\left( 1+R_\mu(M)\left( e_\Omega\D_\mu^{-1}r_\Omega-\frac{1}{z}\right)^{-1}\right)\left( e_\Omega\D_\mu^{-1}r_\Omega-\dfrac{1}{z}\right).
    \end{equation*}
    Moreover, from \eqref{AsymptoticDistorted} we deduce that for $M$ large enough and uniformly in $z\in\mathcal{K}$
    \begin{equation*}
        \norm{R_\mu(M)\left( e_\Omega\D_\mu^{-1}r_\Omega-\frac{1}{z}\right)^{-1}}_{\op(L^2(\R^3))}<1.
    \end{equation*}
    By the Neumann invertibility criterion, together with \eqref{HInverse} and \eqref{MITInverse}, we deduce $z\not\in\spec(H_\mu(M))$ and
    \begin{equation*}
        -z(1+z(H_\mu(M)-z)^{-1})=-zS(z)\sum_{n=0}^{+\infty}(R_\mu(M)zS(z))^n
    \end{equation*}
    from which we get \eqref{Crucial} after some easy simplifications.
\end{proof}

\subsection{Resonance correspondence}

We now focus on the spectrum of $H_\mu(M)$ near an eigenvalue of $\D_\mu$. 
Let $\lambda_\infty\in\spec_\disc(\D_\mu)$ be semi-simple and $m_\infty$ be its multiplicity. 
Let $\disk$ be an open disk centered in $\lambda_\infty$ such that $\overline{\disk}\setminus\set{\lambda_\infty}$ contains no other point of $\spec(\D_\mu)$ and $\partial\disk$ be the positively oriented boundary of $\disk$. 
Thanks to Proposition \ref{SpectrumNearTarget}, $H_\mu(M)$ has no spectrum on $\partial\disk$. 
One defines 
\begin{equation*}
    \left\{
    \begin{array}{ll}
        \Pi(M):=-\dfrac{1}{2i\pi}\displaystyle\int_{\partial\disk}(H_\mu(M)-z)^{-1}dz.\\
        \Pi_\infty:=e_\Omega\left(-\dfrac{1}{2i\pi}\displaystyle\int_{\partial\disk}(\D_\mu-z)^{-1}dz\right) r_\Omega
    \end{array}.
    \right.
\end{equation*}

\begin{lemma}
    In $\op(L^2(\R^3))$
    \begin{equation}\label{AsymptoticRiesz}
        \Pi(M)=\Pi_\infty+O\left(\frac{1}{\sqrt{M}}\right).
    \end{equation}
    \begin{equation}\label{AsymptoticHRiesz}
        H_\mu(M)\Pi(M)=\lambda_\infty\Pi_\infty+O\left(\frac{1}{\sqrt{M}}\right).
    \end{equation}
\end{lemma}

\begin{proof}
    Thanks to \eqref{AsymptoticDistorted} and \eqref{Crucial} one has uniformly in $z\in\partial\disk$
    \begin{equation}\label{AsymptoticResolvent}
        (H_\mu(M)-z)^{-1}=e_\Omega(\D_\mu-z)^{-1}r_\Omega+O\left(\frac{1}{\sqrt{M}}\right).
    \end{equation}
    Integrating \eqref{AsymptoticResolvent} over $\partial\disk$ we get \eqref{AsymptoticRiesz}. 
    Moreover 
    \begin{equation*}
        z(H_\mu(M)-z)^{-1}=-1+H_\mu(M)(H_\mu(M)-z)^{-1}
    \end{equation*}
    therefore 
    \begin{equation}\label{HRiesz}
        -\frac{1}{2i\pi}\int_{\partial\disk} z(H_\mu(M)-z)^{-1}dz=H_\mu(M)\Pi(M).
    \end{equation}
    Similarly and using that $\lambda_\infty$ is a semi-simple eigenvalue of $\D_\mu$ we get
    \begin{align*}
        e_\Omega\left(-\frac{1}{2i\pi}\int_{\partial\disk} z(\D_\mu-z)^{-1}dz\right) r_\Omega&=e_\Omega\D_\mu\left(-\frac{1}{2i\pi}\int_{\partial\disk} (\D_\mu-z)^{-1}dz\right) r_\Omega\\
        &=\lambda_\infty\Pi_\infty.
    \end{align*}
    Multiplying \eqref{AsymptoticResolvent} by $z$ and integrating over $\partial\disk$ we finally get \eqref{AsymptoticHRiesz}.
\end{proof}

\begin{proposition}\label{ResonanceCorrespondence}
    For $M$ large enough, $H_\mu(M)$ has $m_\infty$ eigenvalues repeated according to their multiplicity in $\disk$ and 
    \begin{equation*}
        \sup_{\lambda\in\spec(H_\mu(M))\cap\disk}\abs{\lambda-\lambda_\infty}\lesssim\frac{1}{\sqrt{M}}.
    \end{equation*}
\end{proposition}

\begin{proof}
    Thanks to \eqref{AsymptoticRiesz}, $\Pi(M)$ and $\Pi_\infty$ have the same rank for $M$ large enough. 
    This proves that $H_\mu(M)$ has $m_\infty$ eigenvalues in $\disk$, counted with algebraic multiplicity. 
    Let $\psi$ be a normalized eigenvector of $H_\mu(M)$ for an eigenvalue $\lambda$. 
    Taking the scalar products of $\psi$ with the identities \eqref{AsymptoticRiesz} and \eqref{AsymptoticHRiesz} applied to $\psi$ we get
    \begin{equation*}
        \left\{
        \begin{array}{ll}
            \abs{ 1-\displaystyle\ps{\psi}{\Pi_\infty\psi}_{L^2(\R^3)}}\lesssim\dfrac{1}{\sqrt{M}}\\
            \abs{\lambda-\displaystyle\lambda_\infty\ps{\psi}{\Pi_\infty\psi}_{L^2(\R^3)}}\lesssim\dfrac{1}{\sqrt{M}}
        \end{array}
        \right.
    \end{equation*}
    from which we get the result.
\end{proof}

\begin{figure}[htbp]
    \centering
    \begin{tikzpicture}[scale=2]
        \draw[->] (0.2,0) -- (3.5,0) node[right] {$\Re z$};
        \draw[->] (0.5,-1.5) -- (0.5,0.5) node[above] {$\Im z$};
        
        \draw[very thick, blue] (1,0) -- (3,0);
        \node[above, blue] at (3,0.2) {$\sigma_0$};
        
        \draw[thick,red,-]
            (1,0)
            .. controls (1,-0.8) and (1.8,-1.0)
            .. (3,-1.2);
        
        \node[red] at (1.4,-1.2) {$\sigma_\mu$};
        
        \fill (1,0) circle (1.5pt);
        \node[below] at (1,0.5) {$1$};
        
        \fill[red] (1.5,-0.3) circle (1pt);
        \fill[red] (2.5,-0.1) circle (1pt);
        
        \fill[red] (2.2,-0.8) circle (1pt);
        \fill[red] (2.7,-0.9) circle (1pt);
        
        \fill[red] (2,-0.4) circle (1pt);
        \node[below][red] at (2,-0.07) {$\lambda_\infty$};

        \draw (2,-0.4) circle (0.35);
        \node at (1.6,-0.65) {$\disk$};
        
        \node[green] at (2.1,-0.5) {$\times$};
        \node[green] at (2.25,-0.3) {$\times$};
        \node[green] at (1.85,-0.6) {$\times$};
        \node[green] at (1.9,-0.4) {$\times$};
    \end{tikzpicture}
    \caption{The red points are the discrete eigenvalues of $\D_\mu$. The green crosses are the eigenvalues of $H_\mu(M)$ in $\disk$.}    
    \label{Resonance correspondence}
\end{figure}
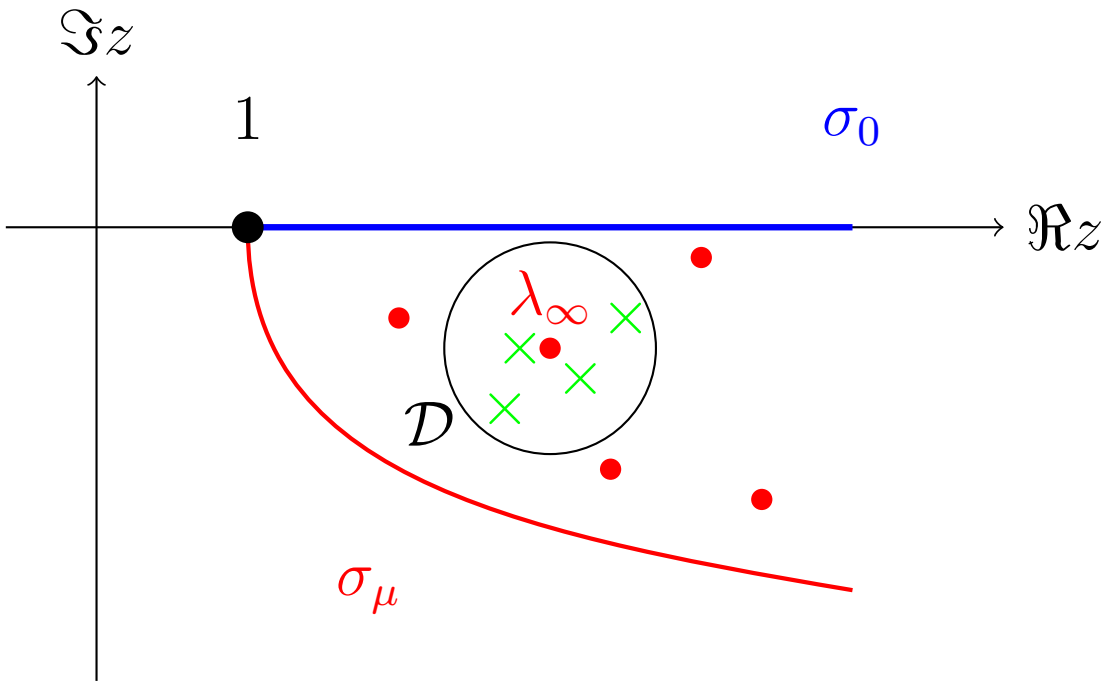

\subsection{Finite-dimensional reduction}

The goal is now to get the first correction in the asymptotics of the eigenvalues of $H_\mu(M)$ located in $\disk$. 
For this, we use Kato's trick which consists in transporting $H_\mu(M)$ to the fixed finite-dimensional space $\ran(\Pi_\infty)$. 
We denote 
\begin{equation*}
    I(M):=1-\Pi_\infty+\Pi(M)\Pi_\infty.
\end{equation*}
Recall that, for $M$ large enough, $I(M)$ is invertible thanks to Neumann's invertibility criterion since \eqref{AsymptoticRiesz} yields
\begin{equation*}
    \norm{\Pi_\infty-\Pi(M)\Pi_\infty}_{\op(L^2(\R^3))}<1.
\end{equation*}

\begin{proposition}\label{Reduction}
    For $M$ large enough, the spectrum of 
    \begin{equation*}
        E(M):=\Pi_\infty I(M)^{-1}H_\mu(M)\Pi(M)I(M)\Pi_\infty
    \end{equation*}
    is $\set{ 0}\cup(\spec(H_\mu(M))\cap\disk)$.
\end{proposition}

\begin{proof}
    First $0\in\spec(E(M))$ since $E(M)=0$ on $\ker(\Pi_\infty)$.
    Moreover, since $E(M)$ has finite rank, $\spec(E(M))\setminus\set{0}$ consists of eigenvalues.
    
    The key property is 
    \begin{equation}\label{VRange}
        I(M)\ran(\Pi_\infty)=\ran(\Pi(M)).
    \end{equation}
    The direct inclusion of \eqref{VRange} is clear since $I(M)\Pi_\infty=\Pi(M)\Pi_\infty$.
    Since $\Pi_\infty$ and $\Pi(M)$ have the same rank and $I(M)$ is invertible, we deduce that $I(M)\ran(\Pi_\infty)$ and $\ran(\Pi(M))$ have the same dimension.
    This yields \eqref{VRange}.

    Pick $\lambda\in\spec(E(M))\setminus\set{ 0}$ and $\psi\in L^2(\R^3)\setminus\set{ 0}$ such that 
    \begin{equation}\label{EigenEquation}
        E(M)\psi=\lambda\psi.
    \end{equation}
    Then \eqref{EigenEquation} and \eqref{VRange} imply that $\psi\in\ran(\Pi_\infty)$, $I(M)\psi\in\ran(\Pi(M))\setminus\set{0}$, and $H_\mu(M)I(M)\psi=\lambda I(M)\psi$.
    Hence $\lambda\in\spec(H_\mu(M))\cap\disk$. 
    The converse follows similarly.
\end{proof}

The goal is now to obtain the behaviour of the effective operator $E(M)$ for large $M$. 
For this, we first derive sharper expansions related to $\Pi(M)$.

\begin{lemma}
    In $\op(L^2(\R^3))$
    \begin{equation}\label{AsymptoticRieszSandwich}
        \Pi_\infty\Pi(M)\Pi_\infty=\Pi_\infty-\lambda_\infty^2B_0(M)+O\left(\dfrac{1}{M^2}\right)
    \end{equation}
    \begin{equation}\label{AsymptoticHRieszSandwich}
        \Pi_\infty H_\mu(M)\Pi(M)\Pi_\infty=\lambda_\infty\Pi_\infty-2\lambda_\infty^3B_0(M)-\frac{\lambda_\infty^2}{M}B_1+O\left(\dfrac{1}{M^2}\right)
    \end{equation}
    where
    \begin{equation*}
        \left\{
        \begin{array}{ll}
            B_0(M):=\Pi_\infty (e_\Ob V_M K_{\overline{\mu}} r_\Omega)^* e_\Ob V_M K_\mu r_\Omega \Pi_\infty\\
            B_1:=\Pi_\infty e_\Omega K_{\overline{\mu}}^* U K_\mu r_\Omega \Pi_\infty
        \end{array}.
        \right.
    \end{equation*}
\end{lemma}

\begin{proof}
    The eigenvalue $\lambda_\infty$ of $\D_\mu$ being semi-simple one has 
    \begin{equation*}
        \left\{
        \begin{array}{ll}
            \Pi_\infty e_\Omega(\D_\mu-z)^{-1}r_\Omega=e_\Omega(\D_\mu-z)^{-1}r_\Omega\Pi_\infty=\dfrac{1}{\lambda_\infty-z}\Pi_\infty\\
            \Pi_\infty S(z)=S(z)\Pi_\infty=\dfrac{\lambda_\infty}{\lambda_\infty-z}\Pi_\infty
        \end{array}
        \right.
    \end{equation*}
    and then 
    \begin{equation*}
        \Pi_\infty S(z)R_\mu(M)S(z)\Pi_\infty=\frac{\lambda_\infty^2}{(\lambda_\infty-z)^2}\Pi_\infty R_\mu(M)\Pi_\infty.
    \end{equation*}
    Since the projector
    \begin{equation*}
        -\frac{1}{2i\pi}\int_{\partial\disk}(\D_\mu-z)^{-1}dz
    \end{equation*}
    is bounded from $L^2(\Omega)$ into $H^2(\Omega)$ (again see Proposition \ref{DistortedEllipticRegularity}), \eqref{DistortedAsymptoticSobolev} yields
    \begin{equation}\label{MissIdea}
        r_\Omega R_\mu(M)\Pi_\infty=\frac{K_{\overline{\mu}}^* U K_\mu r_\Omega\Pi_\infty}{M}+O\left(\frac{1}{M^2}\right)
    \end{equation}
    in $\op(L^2(\R^3),L^2(\Omega))$. We conclude that 
    \begin{equation*}
        \Pi_\infty S(z)R_\mu(M)S(z)\Pi_\infty=\frac{\lambda_\infty^2}{(\lambda_\infty-z)^2}\frac{B_1}{M}+O\left(\frac{1}{M^2}\right).
    \end{equation*}
    Also, writing $S(z)=\indic_\Ob+e_\Omega(1+z(\D_\mu-z)^{-1})r_\Omega$ we get
    \begin{align*}
        &\Pi_\infty S(z)R_\mu(M)S(z)R_\mu(M)S(z)\Pi_\infty\\
        &=\frac{\lambda_\infty^2}{(\lambda_\infty-z)^2}(\Pi_\infty R_\mu(M)\indic_\Ob R_\mu(M)\Pi_\infty+\Pi_\infty R_\mu(M)e_\Omega(1+z(\D_\mu-z)^{-1})r_\Omega R_\mu(M)\Pi_\infty).
    \end{align*}
    From \eqref{DistortedAsymptoticO} we get 
    \begin{equation*}
        \indic_\Ob R_\mu(M)\Pi_\infty=e_\Ob V_M K_\mu r_\Omega \Pi_\infty+O\left(\frac{1}{M^{3/2}}\right).
    \end{equation*}
    The latter is still true with $\Pi_\infty^*$ instead of $\Pi_\infty$ since it is the Riesz-projection associated with $\overline{\lambda_\infty}$ and $\overline{\mu}$ instead of $\mu$. 
    Doing so and taking the adjoint, we find
    \begin{equation*}
        \Pi_\infty R_\mu(M)\indic_\Ob=\Pi_\infty (e_\Ob V_M K_{\overline{\mu}} r_\Omega )^*+O\left(\frac{1}{M^{3/2}}\right)
    \end{equation*}
    and then 
    \begin{equation*}
        \Pi_\infty R_\mu(M)\indic_\Ob R_\mu(M) \Pi_\infty=\Pi_\infty (e_\Ob V_M K_{\overline{\mu}} r_\Omega )^*e_\Ob V_M K_\mu r_\Omega \Pi_\infty +O\left(\frac{1}{M^2}\right).
    \end{equation*}
    Similarly, considering the adjoint of \eqref{MissIdea}, we also have
    \begin{equation*}
        \Pi_\infty R_\mu(M)e_\Omega=O\left(\frac{1}{M}\right)
        \quad\text{in }\op(L^2(\Omega),L^2(\R^3)).
    \end{equation*}
    Together with \eqref{MissIdea}, we get
    \begin{equation*}
        \Pi_\infty R_\mu(M)e_\Omega
        (1+z(\D_\mu-z)^{-1})
        r_\Omega R_\mu(M)\Pi_\infty
        =O\left(\frac{1}{M^2}\right).
    \end{equation*}
    We conclude that 
    \begin{equation*}
        \Pi_\infty S(z)R_\mu(M)S(z)R_\mu(M)S(z)\Pi_\infty=\frac{\lambda_\infty^2}{(\lambda_\infty-z)^2}B_0(M)+O\left(\frac{1}{M^2}\right).
    \end{equation*}
    Finally, from \eqref{Crucial} we get 
    \begin{equation}\label{AsymptoticResolventSandwich}
        \Pi_\infty(H_\mu(M)-z)^{-1}\Pi_\infty=\frac{\Pi_\infty}{\lambda_\infty-z}+\frac{\lambda_\infty^2}{(\lambda_\infty-z)^2}\left( zB_0(M)+\frac{B_1}{M}\right)+O\left(\frac{1}{M^2}\right).
    \end{equation}
    To get \eqref{AsymptoticRieszSandwich}, we integrate \eqref{AsymptoticResolventSandwich} over $\partial\disk$. 
    To get \eqref{AsymptoticHRieszSandwich}, we multiply \eqref{AsymptoticResolventSandwich} by $z$ and integrate over $\partial\disk$ (see \eqref{HRiesz}).
\end{proof}

We now have all the ingredients needed to get the asymptotic expansion of $E(M)$.

\begin{proposition}
    In $\op(L^2(\R^3))$
    \begin{equation}\label{AsymptoticEffective}
        E(M)=\lambda_\infty\Pi_\infty-\lambda_\infty^3B_0(M)-\frac{\lambda_\infty^2}{M}B_1+O\left(\dfrac{1}{M^2}\right).
    \end{equation}
\end{proposition}

\begin{proof} 
    Combining 
    \begin{equation*}
        I(M)^{-1}=\sum_{n=0}^{+\infty}(\Pi_\infty-\Pi(M)\Pi_\infty)^n
    \end{equation*}
    with \eqref{AsymptoticRiesz} and \eqref{AsymptoticRieszSandwich} we get
    \begin{equation*}
        \Pi_\infty I(M)^{-1}=\Pi_\infty+\lambda_\infty^2B_0(M)+O\left(\frac{1}{M^2}\right).
    \end{equation*}
    Combining the latter equation with $\Pi(M)I(M)\Pi_\infty=\Pi(M)\Pi_\infty$, \eqref{AsymptoticHRiesz} and \eqref{AsymptoticHRieszSandwich} we get
    \begin{equation*}
        E(M)=\lambda_\infty\Pi_\infty-2\lambda_\infty^3B_0(M)-\frac{\lambda_\infty^2}{M}B_1+\lambda_\infty^2B_0(M)H_\mu(M)\Pi(M)\Pi_\infty+O\left(\frac{1}{M^2}\right).
    \end{equation*}
    To conclude, using \eqref{AsymptoticHRieszSandwich} again and
    \begin{equation*}
        B_0(M)=O\left(\frac{1}{M}\right),
    \end{equation*}
    we conclude
    \begin{equation*}
        B_0(M)H_\mu(M)\Pi(M)\Pi_\infty=\lambda_\infty B_0(M)+O\left(\frac{1}{M^2}\right)
    \end{equation*}
    which eventually yields \eqref{AsymptoticEffective}.
\end{proof}

\subsection{Main result}

It remains to identify the first-order correction to the non-zero eigenvalues of $E(M)$. 
For this, we compute the matrix elements of the expansion \eqref{AsymptoticEffective} in a suitable basis of $\ran(\Pi_\infty)$.

\begin{theorem}\label{ResonanceAsymptotic}
    Let $(\psi_1,\ldots,\psi_{m_\infty})$ be a basis of
    $\ker(\D_\mu-\lambda_\infty)$ and
    $(\phi_1,\ldots,\phi_{m_\infty})$ be a basis of
    $\ker(\D_{\overline{\mu}}-\overline{\lambda_\infty})$ such that $\ps{\phi_i}{\psi_j}_{L^2(\Omega)}=\delta_{ij}$. 
    Denote by $(\nu_1,\ldots,\nu_{m_\infty})$, repeated according to
    their algebraic multiplicities, the eigenvalues of the matrix
    \begin{equation*}
        A:=\left(\ps{\phi_i}{(T-\lambda_\infty)\psi_j}_{L^2(\Sigma)}\right)_{ij}.
    \end{equation*}
    Then, for any enumeration $\spec(H_\mu(M))\cap\disk=\set{\lambda_1(M),\ldots,\lambda_{m_\infty}(M)}$,
    where the eigenvalues are repeated according to their algebraic multiplicities, one has
    \begin{equation*}
        \inf_{\sigma\in\mathfrak{S}_{m_\infty}}\sup_{k=1,\ldots,m_\infty}\left|\lambda_k(M)-\lambda_\infty-\frac{\nu_{\sigma(k)}}{2M}\right|=\left\{
        \begin{array}{ll}
            o\left(\dfrac{1}{M}\right) &\mbox{ in general}\\
            O\left(\dfrac{1}{M^2}\right) &\mbox{ if } A \mbox{ is diagonalizable}
        \end{array}
        \right.
    \end{equation*}
    where $\mathfrak{S}_{m_\infty}$ denotes the symmetric group on $\{1,\ldots,m_\infty\}$.
\end{theorem}

\begin{proof}
    Thanks to Proposition \ref{Reduction}, $\spec(H_\mu(M))\cap\disk$ is the spectrum of the matrix 
    \begin{equation*}
        \left(\ps{e_\Omega\phi_i}{E(M)e_\Omega\psi_j}_{L^2(\R^3)}\right)_{ij}.
    \end{equation*}
    Thanks to Kato's theory we only need to prove that 
    \begin{equation}\label{AsymptoticEffectiveMatrix}
        \ps{e_\Omega\phi_i}{E(M)e_\Omega\psi_j}_{L^2(\R^3)}=\lambda_\infty\delta_{ij}+\frac{1}{2M}\ps{\phi_{i\vert\Sigma}}{(T-\lambda_\infty)\psi_{j\vert\Sigma}}_{L^2(\Sigma)}+O\left(\frac{1}{M^2}\right).    
    \end{equation}
    First
    \begin{equation*}
        \ps{e_\Omega\phi_i}{B_0(M)e_\Omega\psi_j}_{L^2(\R^3)}=\ps{V_M  K_{\overline{\mu}}\phi_i}{V_M K_\mu\psi_j}_{L^2(\Ob)}.
    \end{equation*}
    A polarization identity together with Lemma \ref{ExponentialEstimateImproved} (with $s=2$) yields
    \begin{equation*}
        \ps{V_M  K_{\overline{\mu}}\phi_i}{V_M K_\mu\psi_j}_{L^2(\Ob)}=\frac{1}{2M}\ps{(\D^{-1} K_{\overline{\mu}}\phi_i)_{\vert\Sigma}}{(\D^{-1} K_\mu\psi_j)_{\vert\Sigma}}_{L^2(\Sigma)}+O\left(\frac{1}{M^2}\right).
    \end{equation*}
    From $\D\chi_{\vert\Omega}=-i\alpha\cdot(\nabla\chi_{\vert\Omega})+\chi_{\vert\Omega}\D_\mu$ (since $J_\mu=I_3$ and $a_\mu=0$ in $\set{ F=0}$) we get $\D^{-1}K_\mu=\chi_{\vert\Omega}\D_\mu^{-1}$ and hence 
    \begin{equation}\label{Important}
        \left\{
        \begin{array}{ll}
            \D^{-1} K_\mu\psi_j=\dfrac{1}{\lambda_\infty}\chi_{\vert\Omega}\psi_j\\
            \D^{-1} K_{\overline{\mu}}\phi_i=\dfrac{1}{\overline{\lambda_\infty}}\chi_{\vert\Omega}\phi_i
        \end{array}.
        \right.
    \end{equation}
    We deduce that 
    \begin{equation}\label{AsymptoticB0}
        \ps{e_\Omega\phi_i}{B_0(M)e_\Omega\psi_j}_{L^2(\R^3)}=\frac{1}{2\lambda_\infty^2M}\ps{\phi_{i\vert\Sigma}}{\psi_{j\vert\Sigma}}_{L^2(\Sigma)}+O\left(\frac{1}{M^2}\right).
    \end{equation}
    Second
    \begin{equation*}
        \ps{e_\Omega\phi_i}{B_1e_\Omega\psi_j}_{L^2(\R^3)}=\ps{K_{\overline{\mu}}\phi_i }{U  K_\mu\psi_j}_{L^2(\Omega)}.
    \end{equation*}
    Thanks to \eqref{Important} we get
    \begin{equation*}
        \ps{K_{\overline{\mu}}\phi_i }{U  K_\mu\psi_j}_{L^2(\Omega)} = \frac{1}{\lambda_\infty}\ps{\D(\chi_{\vert\Omega}\phi_i) }{U  K_\mu\psi_j}_{L^2(\Omega)}.
    \end{equation*}
    An integration by parts combined with the fact that $(\beta-i\alpha\cdot\nabla)(U K_\mu\psi_j)=0$ yields
    \begin{equation*}
        \ps{\D(\chi_{\vert\Omega}\phi_i)}{U  K_\mu\psi_j}_{L^2(\Omega)}=\ps{(-i\alpha\cdot n)(\chi_{\vert\Omega}\phi_i)_{\vert\Sigma}}{(U  K_\mu\psi_j)_{\vert\Sigma}}_{L^2(\Sigma)}.
    \end{equation*}
    Since $P^-\phi_{i\vert\Sigma}=0$, we have $(-i\alpha\cdot n)\phi_{i\vert\Sigma}=P^-\beta\phi_{i\vert\Sigma}$ and thanks to Proposition \ref{BoundaryDirac}
    \begin{equation*}
        \ps{(-i\alpha\cdot n)(\chi_{\vert\Omega}\phi_i)_{\vert\Sigma}}{(U  K_\mu\psi_j)_{\vert\Sigma}}_{L^2(\Sigma)}=-\frac{1}{2}\ps{\beta\phi_{i\vert\Sigma}}{P^-\beta T(\D^{-1} K_\mu\psi_j)_{\vert\Sigma}}_{L^2(\Sigma)}.
    \end{equation*}
    Using again \eqref{Important} and $\beta P^-\beta=P^+$ we get
    \begin{equation*}
        \ps{\beta\phi_{i\vert\Sigma}}{P^-\beta T(\D^{-1} K_\mu\psi_j)_{\vert\Sigma}}_{L^2(\Sigma)}=\frac{1}{\lambda_\infty}\ps{\phi_{i\vert\Sigma}}{T\psi_{j\vert\Sigma}}_{L^2(\Sigma)}.
    \end{equation*}
    Finally
    \begin{equation}\label{B1Simplification}
        \ps{e_\Omega\phi_i}{B_1e_\Omega\psi_j}_{L^2(\R^3)}=-\frac{1}{2\lambda_\infty^2}\ps{\phi_{i\vert\Sigma}}{T\psi_{j\vert\Sigma}}_{L^2(\Sigma)}.
    \end{equation}
    Combining \eqref{AsymptoticEffective}, \eqref{AsymptoticB0} and \eqref{B1Simplification} we get \eqref{AsymptoticEffectiveMatrix}.
\end{proof}

\section{Application to the well-in-the-island model}

\subsection{The configuration}

In this section, we consider the well-in-the-island configuration, i.e., $\Omega=\Omega_{\inter}\cup\Omega_{\exter}$, where $\Omega_{\inter}$ and $\Omega_{\exter}$ are disjoint, $\Omega_{\inter}$ is bounded, and $\Omega_{\exter}$ is unbounded and connected (see Figure \ref{WellInTheIsland}).
For $\bullet=\inter,\exter$, denote by $\D^\bullet$ the MIT bag operator in $\Omega_\bullet$.
The spectrum of $\D^{\inter}$ is purely discrete, whereas the spectrum of $\D^{\exter}$ is purely continuous.
We are interested in the origin of the eigenvalues of $\D^{\inter}$, since the spectrum of $H(M)$ is purely continuous.

We assume that the deformation function $F$ satisfies $\Ob\cup\Omega_{\inter}\subset\set{ F=0}$. 

\begin{lemma}
    One has $z\not\in\spec(\D_\mu)$ if and only if $z\not\in\spec(\D^{\inter})$ and $z\not\in\spec(\D^{\exter}_\mu)$. 
    In that case, if $\phi\in L^2(\Omega)$ then
    \begin{equation}\label{Decoupling}
        (\D_\mu-z)^{-1}\phi=\left\{
        \begin{array}{ll}
            (\D^{\inter}-z)^{-1}\phi_{\vert\Omega_{\inter}} &\mbox{ on } \Omega_{\inter}\\
            (\D^{\exter}_\mu-z)^{-1}\phi_{\vert\Omega_{\exter}} &\mbox{ on } \Omega_{\exter}
        \end{array}.
        \right.
    \end{equation}
\end{lemma}

\begin{proof}
    If $\psi\in\MIT(\Omega)$ then $\psi_{\vert\Omega_\bullet}\in\MIT(\Omega_\bullet)$ and 
    \begin{equation*}
        \D_\mu\psi=\left\{
        \begin{array}{ll}
            \D^{\inter}\psi_{\vert\Omega_{\inter}} &\mbox{ on } \Omega_{\inter}\\
            \D^{\exter}_\mu\psi_{\vert\Omega_{\exter}} &\mbox{ on } \Omega_{\exter}
        \end{array}.
        \right.
    \end{equation*}
    This follows from the choice of $F$, which makes the distortion trivial on $\Omega_{\inter}$. 
    Moreover, if $\psi_\bullet\in\MIT(\Omega_\bullet)$ then with 
    \begin{equation*}
        \psi:=\left\{
        \begin{array}{ll}
            \psi_{\inter} &\mbox{ on } \Omega_{\inter}\\
            \psi_{\exter} &\mbox{ on } \Omega_{\exter}
        \end{array}
        \right.
    \end{equation*}
    one has $\psi\in\MIT(\Omega)$. 
    This follows from the fact that $\Omega_{\inter}$ and $\Omega_{\exter}$ are disjoint.
    The result follows immediately from these two facts.
\end{proof}

Let $\lambda_\infty\in\spec_\disc(\D^{\inter})$. Applying the previous lemma with $\mu=0$, we deduce that $\lambda_\infty$ is an embedded eigenvalue of $\D$.
Now assume that $\mu\notin\R$.
First, $\lambda_\infty$ is isolated in $\spec(\D_\mu)$.
Indeed, $\D^{\exter}_\mu$ has no spectrum in $\sigma_0\setminus\set{\pm1}$ by Rellich's theorem (see \cite{dumantAbsenceRealResonances2025}).
Combining \eqref{Decoupling} with the analyticity of $z\mapsto(\D^{\exter}_\mu-z)^{-1}$ near $\lambda_\infty$ and the self-adjointness of $\D^{\inter}$, we conclude that $\lambda_\infty$ is a semi-simple eigenvalue of $\D_\mu$.
In particular, all the results of the previous section hold in this situation.
Hence $\lambda_\infty$ emerges as the limit of resonances of $H(M)$.
Notice that, thanks to \eqref{Decoupling}, one has  
\begin{equation}
    e_\Omega(\D_\mu-z)^{-1}r_\Omega=e_{\Omega_{\inter}}(\D^{\inter}-z)^{-1} r_{\Omega_{\inter}} + e_{\Omega_{\exter}}(\D^{\exter}_\mu-z)^{-1} r_{\Omega_{\exter}}
\end{equation}
and in particular 
\begin{equation*}
    \Pi_\infty=e_{\Omega_{\inter}}\left(-\frac{1}{2i\pi}\int_{\partial\disk}(\D^{\inter}-z)^{-1}dz\right) r_{\Omega_{\inter}}
\end{equation*}
is self-adjoint and localizes in $\Omega_{\inter}$.

\subsection{Propagator expansion} 
We now investigate the dynamical consequences of the previous resonance analysis.
Following the approach of \cite{hunzikerResonancesMetastableStates1990}, we derive a resonance expansion of the localized propagator.
For states spectrally localized near $\lambda_\infty$, the long-time evolution is governed by the resonances of $H(M)$.
The following proposition makes this relation precise.

\begin{proposition}\label{PropagatorExpansion}
    Assume that $\lambda_\infty$ and $\Im\mu$ have the same sign.
    Let $g\in C^\infty_c(\R\cap\disk)$ such that $g=1$ on a neighborhood of $\lambda_\infty$.
    For all $t>0$ and $M$ sufficiently large, one has in $\op(L^2(\R^3))$
    \begin{equation}
        \Pi_\infty g(H(M))e^{-itH(M)}\Pi_\infty=-\Pi_\infty\left(\sum_{\lambda\in\spec(H_\mu(M))\cap\disk}Q_\lambda(M,t)\right)\Pi_\infty+O\left(\frac{1}{M^2t^\infty}\right)
    \end{equation}
    where $Q_\lambda(M,t)$ is the residue of $z\mapsto e^{-itz}(H_\mu(M)-z)^{-1}$ at $\lambda$. 
\end{proposition}

\begin{proof}
    Let us denote $I=\disk\cap\R$. 
    By the functional calculus and Stone's formula, we have
    \begin{equation*}
        g( H(M) )e^{-it H(M)}=\frac{1}{2i\pi}\int_Ig(z)e^{-it z}((H(M)-z-i0)^{-1}-(H(M)-z+i0)^{-1})dz.
    \end{equation*}
    Assume, for instance, $\lambda_\infty>1$ and $\Im\mu>0$. 
    Since neither $H_\mu(M)$ nor $H_{\overline{\mu}}(M)$ has spectrum in $\sigma_0\setminus\set{\pm1}$ by Rellich's theorem (see \cite{dumantAbsenceRealResonances2025}), we get
    \begin{equation*}
        \left\{
        \begin{array}{ll}
            \spec(H_\mu(M))\cap\disk\subset\C^-\\
            \spec(H_{\overline{\mu}}(M))\cap\disk\subset\C^+
        \end{array}.
        \right.
    \end{equation*}
    Moreover, if $z\in I$ and $0<\varepsilon\ll1$ then by \eqref{LocalizedResolvent}
    \begin{equation*}
        \left\{
        \begin{array}{ll}
            \Pi_\infty(H(M)-z-i\varepsilon)^{-1}\Pi_\infty=\Pi_\infty(H_\mu(M)-z-i\varepsilon)^{-1}\Pi_\infty\\
            \Pi_\infty(H(M)-z+i\varepsilon)^{-1}\Pi_\infty=\Pi_\infty(H_{\overline{\mu}}(M)-z+i\varepsilon)^{-1}\Pi_\infty
        \end{array}.
        \right.
    \end{equation*}
    We deduce that
    \begin{equation*}
        \Pi_\infty g(H(M))e^{-itH(M)}\Pi_\infty=\frac{1}{2i\pi}\int_I g(z)e^{-it z}\Upsilon(M,z)dz,
    \end{equation*}
    where $\Upsilon(M,z)=\Pi_\infty\left((H_\mu(M)-z)^{-1}-(H_{\overline{\mu}}(M)-z)^{-1}\right)\Pi_\infty$.

    Choose an open interval $I_0\subset I$ centered at
    $\lambda_\infty$ such that $g=1$ on $I_0$.
    We can then write
    \begin{align*}
        &\Pi_\infty g(H(M))e^{-itH(M)}\Pi_\infty\\
        &=\frac{1}{2i\pi}\int_{I\setminus I_0}g(z)e^{-it z}\Upsilon(M,z)dz+\frac{1}{2i\pi}\int_{I_0}e^{-it z}\Upsilon(M,z)dz.
    \end{align*}
    We deform the contour of integration in the second integral.
    Let $\disk_0$ be the disk centered at $\lambda_\infty$
    such that $\disk_0\cap\R=I_0$.
    Observe that, for $M$ sufficiently large,
    $\spec(H_\mu(M))\cap\disk$ is contained in
    $\disk_0\cap\C^-$.
    By the residue theorem,
    \begin{align*}
        \frac{1}{2i\pi}\int_{\partial(\C^-\cap\disk_0)}e^{-it z}\Upsilon(M,z)dz=\Pi_\infty\left(\sum_{\lambda\in\spec(H_\mu(M))\cap\disk}Q_\lambda(M,t)\right)\Pi_\infty
    \end{align*}
    where $\partial(\C^-\cap\disk_0)$ is positively oriented. 
    Hence
    \begin{align*}
        \Pi_\infty g(H(M))e^{-itH(M)}\Pi_\infty=-\Pi_\infty\left(\sum_{\lambda\in\spec(H_\mu(M))\cap\disk}Q_\lambda(M,t)\right)\Pi_\infty+R(M,t)
    \end{align*}
    with 
    \begin{equation*}
        R(M,t):=\frac{1}{2i\pi}\left(\int_{I\setminus I_0}g(z)e^{-it z}\Upsilon(M,z)dz+\int_{\C^-\cap\partial\disk_0}e^{-it z}\Upsilon(M,z)dz\right).
    \end{equation*}
    We can integrate by parts in both integrals.
    The boundary terms at the endpoints of $I$ vanish
    because $g$ is compactly supported in $I$.
    Moreover, the boundary terms at the endpoints of $I_0$
    cancel between the two integrals, since $g=1$ on $I_0$.
    Thus, for every $k\geq 0$,
    \begin{equation*}
        R(M,t)=\frac{1}{2i\pi(it)^k}\left(\int_{I\setminus I_0}e^{-it z}\frac{d^k}{dz^k}(g(z)\Upsilon(M,z))dz+\int_{\C^-\cap\partial\disk_0}e^{-it z}\frac{d^k}{dz^k}(\Upsilon(M,z))dz\right).
    \end{equation*}
    Set 
    \begin{equation*}
        \mathcal{K}:=(\supp g\setminus I_0)\cup(\C^-\cap\partial\disk_0)
    \end{equation*}
    and 
    \begin{equation*}
        \mathcal{K}_\varepsilon:=\set{z\in\C\mbox{, } d(z,\mathcal{K})<\varepsilon}.
    \end{equation*}
    Let $\varepsilon_0>0$ such that $\mathcal{K}_{\varepsilon_0}\subset\disk$. 
    For $M$ sufficiently large, $z\mapsto\Upsilon(M,z)$ has no poles in $\mathcal{K}_{\varepsilon_0}$.
    Hence, for every $\varepsilon<\varepsilon_0$ and $\ell\geq0$, Cauchy's estimates yield
    \begin{equation*}
        \sup_{z\in\mathcal{K}}\norm{\frac{d^\ell}{dz^\ell}\Upsilon(M,z)}_{\op(L^2(\R^3))}\leq\frac{\ell!}{\varepsilon^\ell}\sup_{z\in\overline{\mathcal{K}_\varepsilon}}\norm{\Upsilon(M,z)}_{\op(L^2(\R^3))}.
    \end{equation*}
    We conclude that, for all $t>0$ and $M$ sufficiently large,
    \begin{equation*}
        \norm{R(M,t)}_{\op(L^2(\R^3))}\lesssim\frac{1}{t^k}\sup_{z\in\overline{\mathcal{K}_\varepsilon}}\norm{\Upsilon(M,z)}_{\op(L^2(\R^3))}.
    \end{equation*}
    Now we use \eqref{AsymptoticResolventSandwich}. 
    In the well-in-the-island configuration, we can require $\chi=1$ on a neighborhood of $\Ob\cup\Omega_{\inter}$ in such a way that 
    \begin{equation*}
        \left\{
        \begin{array}{ll}
            B_0(M):=\Pi_\infty (e_\Ob V_M r_\Omega)^* e_\Ob V_M r_\Omega \Pi_\infty\\
            B_1:=\Pi_\infty e_\Omega U r_\Omega \Pi_\infty
        \end{array}.
        \right.
    \end{equation*}
    In particular, $B_0(M)$ and $B_1$ are independent of $\mu$.
    Therefore, uniformly in $z\in\overline{\mathcal K_\varepsilon}$,
    \begin{equation*}
        \Upsilon(M,z)=O\left(\frac{1}{M^2}\right).
    \end{equation*}
    The desired estimate follows.

    \begin{figure}[htbp]
        \centering
        \begin{tikzpicture}[scale=1.5]
            \draw[->] (0.2,0) -- (7.4,0) node[right] {$\Re z$};
            \draw[->] (0.6,-3.0) -- (0.6,1.7) node[above] {$\Im z$};

            \draw[very thick,blue] (1.5,0) -- (6.9,0);
            \node[above,blue] at (6.7,0.12) {$\sigma_0$};

            \draw[thick,red]
                (1.5,0)
                .. controls (1.7,-1.6) and (3.2,-2.2)
                .. (6.9,-2.7);
            \node[red] at (2.0,-2.2) {$\sigma_\mu$};

            \fill (1.5,0) circle (1.5pt);
            \node[above] at (1.5,0.08) {$1$};

            \fill[red] (2.3,-0.55) circle (1.5pt);
            \fill[red] (2.7,-1.2) circle (1.5pt);
            \fill[red] (5.8,-0.65) circle (1.5pt);
            \fill[red] (6.3,-1.3) circle (1.5pt);
            \fill[red] (5.4,-1.8) circle (1.5pt);

            \fill[red] (4.5,0) circle (2pt);
            \node[above,red] at (4.5,0.20) {$\lambda_\infty$};

            \node[green!60!black] at (4.17,-0.28) {$\times$};
            \node[green!60!black] at (4.42,-0.50) {$\times$};
            \node[green!60!black] at (4.75,-0.25) {$\times$};
            \node[green!60!black] at (4.65,-0.68) {$\times$};

            \draw[dashed,gray] (4.5,0) circle (1.35);
            \node at (3.32,1.15) {$\disk$};

            \draw[dashed,gray] (4.5,0) circle (0.95);
            \node at (3.65,0.77) {$\disk_0$};

            \draw[blue,opacity=0.18,line width=11pt]
                (3.15,0) -- (5.85,0);
            \node[blue!65!black] at (3.36,0.25) {$I$};

            \draw[very thick]
                (3.55,0.035) -- (5.45,0.035);
            \draw[very thick,->]
                (4.85,0.035) -- (4.35,0.035);

            \node[black,above] at (5.0,0.12) {$I_0$};

            \draw[very thick,->]
                (3.55,0)
                arc[start angle=180,end angle=270,radius=0.95];

            \draw[very thick,->]
                (4.5,-0.95)
                arc[start angle=270,end angle=360,radius=0.95];

        \end{tikzpicture}
        \caption{Deformation of the integration contour from
        $I_0=\disk_0\cap\R$ to
        $(\partial\disk_0)\cap\C^-$ across the resonances
        of $H_\mu(M)$.}
        \label{PropagatorContour}
    \end{figure}
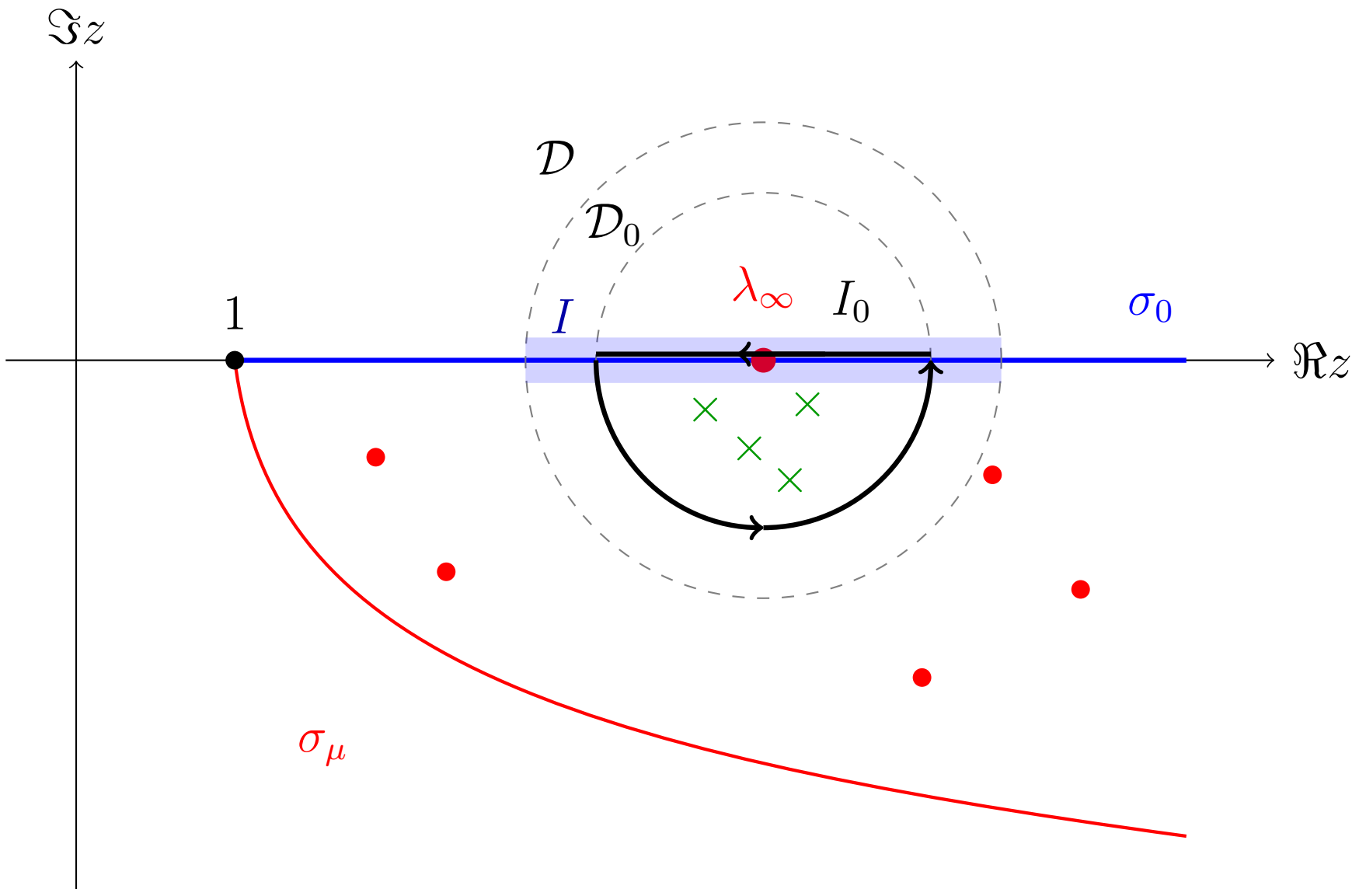
\end{proof}

\begin{remark}\label{LifeTime}
    The singular part of $(H_\mu(M)-z)^{-1}$ at $\lambda$ is 
    \begin{equation*}
        -\sum_{k=1}^{k_\lambda}\frac{(H_\mu(M)-\lambda)^{k-1}\Pi_\lambda}{(z-\lambda)^k}
    \end{equation*}
    for some $1\leq k_\lambda\leq\rank(\Pi_\lambda)$ therefore 
    \begin{align*}
        Q_\lambda(M,t)&=-\sum_{k=1}^{k_\lambda}\frac{1}{(k-1)!}\frac{d^{k-1}}{dz^{k-1}}_{\vert z=\lambda}(e^{-itz})(H_\mu(M)-\lambda)^{k-1}\Pi_\lambda\\
        &=-e^{-it\lambda}\sum_{k=0}^{k_\lambda-1}\frac{(-it)^k}{k!}(H_\mu(M)-\lambda)^k\Pi_\lambda.
    \end{align*}
    Since $e^{-it\lambda}=e^{-it\Re\lambda}e^{t\Im\lambda}$ and $\Im\lambda<0$, the quantity $-\frac{1}{\Im\lambda}$ is interpreted as a lifetime.
\end{remark}

\subsection{Exponentially small resonance widths}

In view of Remark \ref{LifeTime}, we focus on the imaginary parts of the resonances in this subsection.
Our goal is to prove the

\begin{theorem}\label{Tunneling}
    For all $\varepsilon>0$ there exists $C>0$ such that for $M$ large enough 
    \begin{equation*}
        \sup_{\lambda\in\spec(H_\mu(M))\cap\disk}\abs{\Im\lambda}\leq C e^{-M(d(\Omega_{\inter},\Omega_{\exter})-\varepsilon)}.
    \end{equation*}
\end{theorem}

\subsubsection{Agmon-type estimate} 

The key ingredient in the proof of Theorem \ref{Tunneling} is an Agmon-type estimate for the resolvent of $H(M)$ (see \cite{agmonBoundsExponentialDecay1985} for a general exposition).
In contrast with Schr\"odinger operators, the Dirac operator is not bounded from below, so the usual Agmon argument does not directly provide a coercive estimate.

\begin{proposition}\label{AgmonEstimate}
    Let $\varphi\in L^\infty(\R^3)$ be real-valued and such that $\abs{\nabla\varphi}\leq\indic_\Ob$. For all $M\geq0$ 
    \[\norm{e^{M\varphi}H(M)^{-1}e^{-M\varphi}}_{\op( L^2(\R^3))}\leq 1.\]
\end{proposition}

\begin{proof}
    Since $e^{-M\varphi}\in W^{1,\infty}(\R^3)$, multiplication by $e^{-M\varphi}$ preserves $H^1(\R^3)$, and one computes
    \begin{equation}\label{ExponentialConjugate}
        e^{M\varphi}(-i\alpha\cdot\nabla)e^{-M\varphi}=-i\alpha\cdot\nabla+i M\alpha\cdot(\nabla\varphi).
    \end{equation}
    Let $\phi\in L^2(\R^3)$.
    Thanks to \eqref{ExponentialConjugate}, setting $\psi:=e^{M\varphi}H(M)^{-1}e^{-M\varphi}\phi$, we get
    \begin{equation}\label{ExponentialConjugateBis}
        \phi=(\beta-i\alpha\cdot\nabla)\psi+M(\indic_\Ob\beta+i\alpha\cdot(\nabla\varphi))\psi.
    \end{equation}
    Here, we recover coercivity by taking the scalar product with $\beta\psi$.
    Combining \eqref{ExponentialConjugateBis} with $\Re\ps{\beta\psi}{(-i\alpha\cdot\nabla) \psi}_{L^2(\R^3)}=0$ we find
    \begin{equation}\label{AgmonIdentity}
        \Re\ps{\beta\psi}{\phi}_{L^2(\R^3)}=\norm{\psi}_{L^2(\R^3)}^2+M\Re\ps{\psi}{(\indic_\Ob+i\beta\alpha\cdot(\nabla\varphi))\psi}_{L^2(\R^3)}.
    \end{equation}
    The self-adjointness of $\indic_\Ob+i\beta\alpha\cdot(\nabla\varphi)$ and $\abs{\nabla\varphi}\leq\indic_\Ob$ yield
    \begin{align*}
        \norm{(\indic_\Ob+i\beta\alpha\cdot(\nabla\varphi))\psi}_{L^2(\R^3)}^2&=\ps{\psi}{(\indic_\Ob+i\beta\alpha\cdot(\nabla\varphi))^2\psi}_{L^2(\R^3)}\\
        &=\ps{\psi}{(\indic_\Ob^2+\abs{\nabla\varphi}^2+2\indic_\Ob i\beta\alpha\cdot(\nabla\varphi))\psi}_{L^2(\R^3)}\\
        &\leq 2\ps{\psi}{(\indic_\Ob+i\beta\alpha\cdot(\nabla\varphi))\psi}_{L^2(\R^3)}.
    \end{align*}
    Thanks to \eqref{AgmonIdentity} we conclude in particular that 
    \[\Re\ps{\beta\psi}{\phi}_{L^2(\R^3)}\geq\norm{\psi}_{L^2(\R^3)}^2\]
    and the Cauchy--Schwarz inequality eventually provides the expected result
    \[\norm{\phi}_{L^2(\R^3)}\geq\norm{\psi}_{L^2(\R^3)}.\]
\end{proof} 

\subsubsection{Proof of Theorem \ref{Tunneling}}  

Let $\lambda\in\spec(H_\mu(M))\cap\disk$ and let $\psi$ be an associated normalized eigenvector. 
We start with
\begin{equation}\label{ImaginaryStart}
    \Im\lambda=\ps{\psi}{\Im(H_\mu(M)\Pi(M))\psi}_{L^2(\R^3)}.
\end{equation}
Combining \eqref{HRiesz} and \eqref{Crucial} we get
\begin{equation}\label{HRieszDecomposition}
    H_\mu(M)\Pi(M)=\lambda_\infty\Pi_\infty+\sum_{n=1}^{+\infty}\left(-\frac{1}{2i\pi}\int_{\partial\disk} z^nS(z)(R_\mu(M)S(z))^ndz\right).
\end{equation}
Our goal is to identify the imaginary part of each term on the right-hand side of \eqref{HRieszDecomposition}.
Of course, $\Im(\lambda_\infty\Pi_\infty)=0$.
Let us also make the case $n=1$ explicit.
We decompose 
\begin{equation*}
    \left\{
    \begin{array}{ll}
        S(z)=\indic_\Ob+S_{\inter}(z)+S_{\exter}(z)\\
        S_{\inter}(z):=e_{\Omega_{\inter}}(1+z(\D^{\inter}-z)^{-1})r_{\Omega_{\inter}}\\
        S_{\exter}(z):=e_{\Omega_{\exter}}(1+z(\D^{\exter}_\mu-z)^{-1})r_{\Omega_{\exter}}
    \end{array}.
    \right.
\end{equation*}
Then 
\begin{align*}
    S(z)R_\mu(M)S(z)&=\indic_\Ob R_\mu(M)\indic_\Ob+\indic_\Ob R_\mu(M)S_{\inter}(z)+\indic_\Ob R_\mu(M)S_{\exter}(z)\\
    &+S_{\inter}(z) R_\mu(M)\indic_\Ob+S_{\inter}(z) R_\mu(M)S_{\inter}(z)+S_{\inter}(z) R_\mu(M)S_{\exter}(z)\\
    &+S_{\exter}(z) R_\mu(M)\indic_\Ob+S_{\exter}(z) R_\mu(M)S_{\inter}(z)+S_{\exter}(z) R_\mu(M)S_{\exter}(z).
\end{align*}
The terms involving $S_{\exter}(z)$ but not $S_{\inter}(z)$ disappear after multiplication by $z$ and integration over $\partial\disk$ thanks to the analyticity of $S_{\exter}$. Let us analyze the terms involving $S_{\inter}(z)$ or $\indic_\Ob$ but not $S_{\exter}(z)$. One has 
\begin{align*}
    &\indic_\Ob R_\mu(M)\indic_\Ob+\indic_\Ob R_\mu(M)S_{\inter}(z)+S_{\inter}(z) R_\mu(M)\indic_\Ob+S_{\inter}(z) R_\mu(M)S_{\inter}(z)\\
    &=(\indic_\Ob+S_{\inter}(z))R_0(M)(\indic_\Ob+S_{\inter}(z)).
\end{align*}
Also, all the coefficients of the Laurent expansion of $z\mapsto(\D^{\inter}-z)^{-1}$ are self-adjoint therefore
\begin{equation*}
    \indic_\Ob+S_{\inter}(z)=\sum_{\ell=-\infty}^{+\infty}(z-\lambda_\infty)^\ell\Xi_\ell
\end{equation*}
for $0<\abs{ z-\lambda_\infty}\ll1$ and where each $\Xi_\ell$ is self-adjoint. We conclude that 
\begin{align*}
    (\indic_\Ob+S_{\inter}(z))R_0(M)(\indic_\Ob+S_{\inter}(z))=\sum_{\ell=-\infty}^{+\infty}(z-\lambda_\infty)^\ell\Gamma_\ell
\end{align*}
where the coefficients 
\begin{equation*}
    \Gamma_\ell:=\sum_{p+q=\ell}\Xi_p R_0(M) \Xi_q
\end{equation*}
are clearly self-adjoint operators. Since $\Xi_\ell=0$ for $\ell<-1$ we finally conclude that
\begin{align*}
    &\frac{1}{2i\pi}\int_{\partial\disk} z(\indic_\Ob+S_{\inter}(z))R_0(M)(\indic_\Ob+S_{\inter}(z))dz=\Gamma_{-2}+\lambda_\infty\Gamma_{-1}.
\end{align*}
Eventually
\begin{align*}
    &\Im\left(-\frac{1}{2i\pi}\int_{\partial\disk} zS(z)R_\mu(M)S(z)dz\right)\\
    &=\Im\left(-\frac{1}{2i\pi}\int_{\partial\disk} z(S_{\inter}(z) R_\mu(M)S_{\exter}(z)+S_{\exter}(z) R_\mu(M)S_{\inter}(z))dz\right).
\end{align*}
This reveals a tunneling mechanism.
The imaginary part of the resonance is due to the interaction of the resolvent between the interior and exterior regions through the obstacle $\Ob$.
The next lemma shows that this mechanism persists for every term of the series \eqref{HRieszDecomposition}.

\begin{lemma}\label{ImaginaryContribution}
    One has 
    \begin{equation*}
        \Im\left(-\frac{1}{2i\pi}\int_{\partial\disk} z^nS(z)(R_\mu(M)S(z))^ndz\right)=\Im\left(-\frac{1}{2i\pi}\int_{\partial\disk} z^n F_n(M,z)dz\right)
    \end{equation*}
    where
    \begin{equation*}
        F_n(M,z):=\sum_{\substack{X \in \set{\indic_\Ob, S_{\inter}(z) , S_{\exter}(z)}^{n+1} \\ X \not\in \set{ \indic_\Ob, S_{\inter}(z) }^{n+1} \\ X \not\in \set{ \indic_\Ob, S_{\exter}(z) }^{n+1} }} X_1 R_\mu(M) ... X_n R_\mu(M) X_{n+1}
    \end{equation*}
\end{lemma}

\begin{proof}
    Using the expansion formula 
    \begin{equation*}
        (Y_1+...+Y_k)^\ell=\sum_{Z\in\set{ Y_1,...,Y_k}^\ell}Z_1...Z_\ell
    \end{equation*}
    and cutting the sum, we get 
    \begin{equation}\label{BigDecompositionj}
        S(z)\left( R_\mu(M) S(z)\right)^n=F_n(M,z)+G_n^{\inter}(z)+G_n^{\exter}(z)-\indic_\Ob (R_\mu(M)\indic_\Ob)^n
    \end{equation}
    where 
    \begin{equation*}
        G_n^\bullet(z):=\sum_{X\in\set{\indic_\Ob,S_\bullet(z)}^{n+1}}X_1R_\mu(M)...X_nR_\mu(M) X_{n+1}.
    \end{equation*}
    Thanks to the analyticity of $S_{\exter}$ we get
    \begin{equation}
        -\frac{1}{2i\pi}\int_{\partial\disk} z^n(G_n^{\exter}(z)-\indic_\Ob(R_\mu(M)\indic_\Ob)^n)dz=0.
    \end{equation}
    It remains to prove that 
    \begin{equation*}
        -\frac{1}{2i\pi}\int_{\partial\disk} z^n G_n^{\inter}(z)dz
    \end{equation*}
    is self-adjoint. 
    This is a direct consequence of the fact that the coefficients of the Laurent expansion of $G_n^{\inter}$ at $\lambda_\infty$ are all self-adjoint. 
    Let us prove this by recursion. 
    We already saw the case $n=1$. 
    Assume that this holds for some $n\geq 1$, i.e.,
    \begin{equation*}
        G_n^{\inter}(z)=\sum_{\ell=-\infty}^{+\infty}(z-\lambda_\infty)^\ell\Gamma_\ell^{(n)}
    \end{equation*}
    for $0<\abs{ z-\lambda_\infty}\ll1$ and where each $\Gamma_\ell^{(n)}$ is self-adjoint. Thanks to the recursion formula
    \begin{equation*}
        2G_{n+1}^{\inter}(z)=(\indic_\Ob+S_{\inter}(z))R_0(M)G_n^{\inter}(z)+G_n^{\inter}(z)R_0(M)(\indic_\Ob+S_{\inter}(z)).
    \end{equation*}
    we find 
    \begin{equation*}
        G_{n+1}^{\inter}(z)=\frac{1}{2}\sum_{\ell=-\infty}^{+\infty}(z-\lambda_\infty)^\ell\sum_{p+q=\ell}(\Xi_p R_0(M) \Gamma_q^{(n)}+\Gamma_p^{(n)} R_0(M) \Xi_q)
    \end{equation*}
    and the conclusion is straightforward. 
\end{proof}

Having identified the terms contributing to the imaginary part, we now estimate their size.

\begin{lemma}
    There exists $C_0>0$ such that for all $n\geq 1$ and $M$ large enough
    \begin{equation}\label{ContributionBound}
        \norm{-\frac{1}{2i\pi}\int_{\partial\disk} z^n F_n(M,z)dz}_{\op(L^2(\R^3))}\lesssim C_0^ne^{-Md(\Omega_{\exter},\Omega_{\inter})}.
    \end{equation}
\end{lemma}

\begin{proof}
    We first estimate each term of the sum defining $F_n(M,z)$. 
    For this, we consider $X \in \set{\indic_\Ob, S_{\inter}(z) , S_{\exter}(z)}^{n+1}$ such that $X \not\in \set{ \indic_\Ob, S_{\inter}(z) }^{n+1}$ and $X \not\in \set{ \indic_\Ob, S_{\exter}(z) }^{n+1}$. 
    Then there exists $1\leq j<k\leq n+1$ such that either 
    \[(X_j,...,X_k)=(S_{\exter}(z),\indic_\Ob,...,\indic_\Ob,S_{\inter}(z))\]
    or
    \[(X_j,...,X_k)=(S_{\inter}(z),\indic_\Ob,...,\indic_\Ob,S_{\exter}(z)).\]
    For instance, assume that the first case occurs; the second one is treated similarly.
    One has 
    \begin{align*}
        W_n(M,z)&:=X_1 R_\mu(M) ... X_n R_\mu(M) X_{n+1}\\
        &=X_1 R_\mu(M) ... X_{j-1} R_\mu(M)\\
        &\times S_{\exter}(z) R_\mu(M)(\indic_\Ob R_\mu(M))^{k-j-1} S_{\inter}(z) \\
        &\times R_\mu(M) X_{k+1} ... R_\mu(M) X_{n+1}
    \end{align*}
    Let $c_0\geq 1$ such that for $z\in\partial\disk$, $\sharp\in\set{\indic_\Ob,S_{\inter}(z),S_{\exter}(z)}$ and $M$ large enough 
    \begin{equation*}
        \left\{
        \begin{array}{ll}
            \norm{\sharp R_\mu(M) }_{\op(L^2(\R^3))}\leq c_0\\
            \norm{R_\mu(M) \sharp }_{\op(L^2(\R^3))}\leq c_0
        \end{array}.
        \right.
    \end{equation*}
    Then uniformly in $n,z$ and $M$ large enough
    \begin{equation}\label{BeforeAgmon}
        \norm{W_n(M,z)}_{\op(L^2(\R^3))}\lesssim c_0^n\norm{r_{\Omega_{\exter}} R_\mu(M)(\indic_\Ob R_\mu(M))^{k-j-1} e_{\Omega_{\inter}}}_{\op(L^2(\Omega_{\inter}),L^2(\Omega_{\exter}))}.
    \end{equation}
    Thanks to \eqref{Localization} with $\chi\in C^\infty_c(\R^3)$ supported in $\set{ F=0}$ and $\chi=1$ on a neighborhood of $\Ob\cup\Omega_{\inter}$ we get
    \begin{align*}
        r_{\Omega_{\exter}} R_\mu(M)(\indic_\Ob R_\mu(M))^{k-j-1} e_{\Omega_{\inter}} &= (\chi_{\vert\Omega_{\exter}}+i(\D^{\exter}_\mu)^{-1}\alpha\cdot(\nabla\chi_{\vert\Omega_{\exter}})) \\
        &\times r_{\Omega_{\exter}} H(M)^{-1} (\indic_\Ob H(M)^{-1})^{k-j-1} e_{\Omega_{\inter}}.
    \end{align*}
    For $x\in\R^3$ we set
    $$\varphi(x):=\left\{
        \begin{array}{ll}
            d(x,\Omega_{\inter}) &\mbox{ if } x\in\Omega_{\inter}\cup\Ob\\
            d(\Omega_{\exter},\Omega_{\inter}) &\mbox{ otherwise }
        \end{array}.
    \right.$$
    One has
    \begin{align*}
        &r_{\Omega_{\exter}} H(M)^{-1} (\indic_\Ob H(M)^{-1})^{k-j-1} e_{\Omega_{\inter}}\\
        &=e^{-Md(\Omega_{\exter},\Omega_{\inter})} r_{\Omega_{\exter}} e^{M\varphi} H(M)^{-1} e^{-M\varphi} (\indic_\Ob e^{M\varphi} H(M)^{-1} e^{-M\varphi} )^{k-j-1} e_{\Omega_{\inter}}
    \end{align*}
    and thanks to Proposition \ref{AgmonEstimate} (Rademacher's theorem yields $\abs{\nabla\varphi}\leq\indic_\Ob$) we get, uniformly in $n$ and $M$
    \begin{equation}\label{AfterAgmon}
        \norm{r_{\Omega_{\exter}} R_\mu(M) (\indic_\Ob R_\mu(M))^{k-j-1} e_{\Omega_{\inter}}}_{\op(L^2(\Omega_{\inter}),L^2(\Omega_{\exter}))}\lesssim e^{-Md(\Omega_{\exter},\Omega_{\inter})}.
    \end{equation}
    Inserting \eqref{AfterAgmon} into \eqref{BeforeAgmon} we conclude that
    \begin{equation*}
        \norm{X_1 R_\mu(M) ... X_n R_\mu(M) X_{n+1}}_{\op(L^2(\R^3))}\lesssim c_0^n e^{-Md(\Omega_{\exter},\Omega_{\inter})}.
    \end{equation*}
    It remains to sum the latter estimate over all the $X$, then multiply by $z^n$ and integrate over $\partial\disk$. This yields \eqref{ContributionBound} with, for instance
    \begin{equation*}
        C_0 := 3 c_0 \sup_{z\in\partial\disk}\abs{ z}.
    \end{equation*}
\end{proof}

Estimate \eqref{ContributionBound} does not yield a summable bound in $n$ since $C_0$ could be larger than $1$. The following lemma provides a complementary estimate for the tail of the series \eqref{HRieszDecomposition}.

\begin{lemma}
    There exists $C_1>0$ such that for all $n\geq 1$ and $M$ large enough
    \begin{equation}\label{TailBound}
        \norm{-\frac{1}{2i\pi}\int_{\partial\disk} z^nF_n(M,z)dz}_{\op(L^2(\R^3))}\lesssim\left(\frac{C_1}{\sqrt{M}}\right)^n.
    \end{equation}
\end{lemma}

\begin{proof}
    Let $c_1\geq 1$ such that for $z\in\partial\disk$, $\sharp\in\set{\indic_\Ob,S_{\inter}(z),S_{\exter}(z)}$ and $M$ large enough 
    \begin{equation*}
        \norm{\sharp R_\mu(M) }_{\op(L^2(\R^3))}\leq \frac{c_1}{\sqrt{M}}
    \end{equation*}
    Then uniformly in $n,z$ and $M$ large enough, with $X \in \set{\indic_\Ob, S_{\inter}(z) , S_{\exter}(z)}^{n+1}$
    \begin{equation*}
        \norm{X_1 R_\mu(M)...X_n R_\mu(M) X_{n+1} }_{\op(L^2(\R^3))}\lesssim \left(\frac{c_1}{\sqrt{M}}\right)^n.
    \end{equation*}
    It remains to sum the latter estimate over all the $X$ such that $X \not\in \set{ \indic_\Ob, S_{\inter}(z) }^{n+1}$ and $X \not\in \set{ \indic_\Ob, S_{\exter}(z) }^{n+1}$, then multiply by $z^n$ and integrate over $\partial\disk$. This yields \eqref{TailBound} with, for instance
    \begin{equation*}
        C_1 := 3 c_1 \sup_{z\in\partial\disk}\abs{ z}.
    \end{equation*}
\end{proof}

We are now able to show Theorem \ref{Tunneling}.

\begin{proof}
    Combining \eqref{ImaginaryStart}, \eqref{HRieszDecomposition}, Lemma \ref{ImaginaryContribution}, and the Cauchy--Schwarz inequality, we obtain
    \begin{equation}\label{ImaginaryEstimation}
        \abs{\Im\lambda}\leq\sum_{n=1}^{+\infty}\norm{-\frac{1}{2i\pi}\int_{\partial\disk} z^nF_n(M,z)dz}_{\op(L^2(\R^3))}.
    \end{equation}
    We now truncate the sum.
    Let $N\geq 1$.
    We use \eqref{ContributionBound} for the terms indexed by $1\leq n\leq N$ and \eqref{TailBound} for $n>N$.
    For $M$ large enough we get
    \begin{equation*}
        \abs{\Im\lambda}\lesssim C_0^Ne^{-Md(\Omega_{\exter},\Omega_{\inter})}+\left(\frac{C_1}{\sqrt{M}}\right)^{N+1}.
    \end{equation*}
    It remains to choose 
    \[N:=\left\lfloor\frac{Md(\Omega_{\exter},\Omega_{\inter})}{\ln\sqrt{M}}\right\rfloor\] 
    in such a way that for $M$ large enough
    \begin{align*}
        \abs{\Im\lambda} &\leq C_0^{\frac{Md(\Omega_{\exter},\Omega_{\inter})}{\ln\sqrt{M}}}e^{-Md(\Omega_{\exter},\Omega_{\inter})} + \left(\frac{C_1}{\sqrt{M}}\right)^{\frac{Md(\Omega_{\exter},\Omega_{\inter})}{\ln\sqrt{M}}}\\
        &\leq e^{-Md(\Omega_{\exter},\Omega_{\inter})\left(1-\frac{\ln C_0}{\ln\sqrt{M}}\right)}+e^{-Md(\Omega_{\exter},\Omega_{\inter})\left(1-\frac{\ln C_1}{\ln\sqrt{M}}\right)}\\
        &\lesssim e^{-M(d(\Omega_{\exter},\Omega_{\inter})-\varepsilon)}.
    \end{align*}
\end{proof}

\appendix

\section{Estimates for $e^{-Md(x,\Sigma)}$}
\label{MultiplicationEstimates}

\begin{proposition}
    For $M$ large enough
    \begin{equation}\label{First}
        e^{-Md(x,\Sigma)}=O\left(\frac{1}{\sqrt{M}}\right) \mbox{ in } \op(H^1(\Ob),L^2(\Ob)).
    \end{equation}
    More precisely, for $s=1,2$ and $f\in H^s(\Ob)$
    \begin{equation}\label{Third}
        \abs{\norm{e^{-Md(x,\Sigma)}f }_{L^2(\Ob)}^2-\frac{1}{2M}\norm{f}_{L^2(\Sigma)}^2}\lesssim\frac{1}{M^{1+s/2}}\norm{f}_{ H^s(\Ob)}^2.
    \end{equation}
\end{proposition}

\begin{proof}
    For $\eta>0$ set
    \begin{equation*}
        \Ob_\eta:=\set{ x\in\Ob\mbox{, } d(x,\Sigma)<\eta}.
    \end{equation*}
    One has 
    \begin{equation*}
        \norm{e^{-Md(x,\Sigma)}f }_{L^2(\Ob)}^2=\int_{\Ob_\eta}e^{-2Md(x,\Sigma)}\abs{ f(x)}^2dx+\int_{\Ob\setminus\Ob_\eta}e^{-2Md(x,\Sigma)}\abs{ f(x)}^2dx
    \end{equation*}
    and 
    \begin{equation*}
        \int_{\Ob\setminus\Ob_\eta}e^{-2Md(x,\Sigma)}\abs{ f(x)}^2dx\leq e^{-2M\eta}\norm{f}_{L^2(\Ob)}^2.
    \end{equation*}
    Now assume that $\eta$ is small enough so that $\overline{\Ob_\eta}\subset\T$. Then, for $x\in\Ob_\eta$, $\delta(x)=d(x,\Sigma)$ and $\abs{\nabla\delta(x)}=1$. One has
    \[
        e^{-2M\delta}
        =-\frac{1}{2M}\nabla(e^{-2M\delta})\cdot\nabla\delta.
    \]
    Notice that the boundary of $\Ob_\eta$ is $\Sigma\cup\set{\delta=\eta}$ and that the outward normal to $\Ob_\eta$ is
    $-\nabla\delta$ on $\Sigma$ and $\nabla\delta$ on $\set{\delta=\eta}$. An integration by parts then gives
    \begin{align*}
        \int_{\Ob_\eta} e^{-2M\delta}\abs{ f}^2
        &=\frac{1}{M}\int_{\Ob_\eta}e^{-2M\delta}
        \Re(\overline f\nabla f)\cdot\nabla\delta
        +\frac{1}{2M}\int_{\Ob_\eta}e^{-2M\delta}
        \abs{ f}^2\Delta\delta \\
        &+\frac{1}{2M}\int_\Sigma\abs{ f}^2
        -\frac{e^{-2M\eta}}{2M}\int_{\set{\delta=\eta}}\abs{ f}^2.
    \end{align*}
    Since $\Delta\delta\in L^\infty(\Ob_\eta)$, the trace theorem and
    the Cauchy--Schwarz inequality yield
    \begin{equation*}
        \norm{e^{-M\delta}f}_{L^2(\Ob_\eta)}^2\lesssim\frac{1}{M}\norm{f}_{H^1(\Ob_\eta)}^2.
    \end{equation*}
    This provides \eqref{First}. More precisely
    \begin{align*}
        \abs{\norm{e^{-M\delta}f}_{L^2(\Ob_\eta)}^2
        -\frac{1}{2M}\norm{f}_{L^2(\Sigma)}^2
        } &\lesssim
        \frac{1}{M}
        \norm{e^{-M\delta}f}_{L^2(\Ob_\eta)}
        \norm{e^{-M\delta}\nabla f}_{L^2(\Ob_\eta)}
        \notag\\
        &\quad+
        \frac{1}{M}
        \norm{e^{-M\delta}f}_{L^2(\Ob_\eta)}^2
        +e^{-2M\eta}\norm{f}_{H^1(\Ob_\eta)}^2.
    \end{align*}
    Applying \eqref{First} to $f$ we get \eqref{Third} for $s=1$. Applying also \eqref{First} to $\nabla f$ we get \eqref{Third} for $s=2$. 
\end{proof}

\section{Elliptic regularity for $D_\mu$}
\label{DistortedEllipticRegularityAppendix} 

\begin{proposition}
    If $z\in\C\setminus\spec(\D_\mu)$ then $(\D_\mu-z)^{-1}$ is bounded from $H^1(\Omega)$ to $H^2(\Omega)$. 
\end{proposition}

\begin{proof}
    We first prove that if $\psi\in H^1(\R^3)$ satisfies $(\alpha\cdot\nabla_\mu)\psi\in H^1(\R^3)$ then $\psi\in H^2(\R^3)$ and 
    \begin{equation}\label{EllipticEstimate}
        \norm{\psi}_{H^2(\R^3)}\lesssim\norm{(\alpha\cdot\nabla_\mu)\psi}_{H^1(\R^3)}+\norm{\psi}_{H^1(\R^3)}.
    \end{equation}
    We refer to \cite[Lemma 2.2 and its proof]{dumantDiracResonancesNonselfadjoint2026} for the identities and coercivity properties of $\alpha\cdot\nabla_\mu$ used throughout the proof. 
    Pick a scalar function $\chi\in H^2(\R^3)$ and denote by $e_i$ the $i$-th canonical vector of $\C^4$. 
    First 
    \begin{align*}
        \ps{(\alpha\cdot\nabla_{\overline{\mu}})(\chi e_i)}{(\alpha\cdot\nabla_\mu)\psi}_{L^2(\R^3)}&=\ps{\chi e_i}{(-\alpha\cdot\nabla_\mu)(\alpha\cdot\nabla_\mu)\psi}_{L^2(\R^3)}\\
        &=\ps{\chi}{\phi_i}_{L^2(\R^3)}
    \end{align*}
    with $\phi_i\in L^2(\R^3)$ the $i-$th component of $(-\alpha\cdot\nabla_\mu)(\alpha\cdot\nabla_\mu)\psi$. Second,
    \begin{align*}
        \ps{(\alpha\cdot\nabla_{\overline{\mu}})(\chi e_i)}{(\alpha\cdot\nabla_\mu)\psi}_{L^2(\R^3)}&=\ps{\nabla_{\overline{\mu}}\chi}{\nabla_\mu\psi_i}_{L^2(\R^3)}\\
        &=\ps{(-\nabla+a_{\overline{\mu}})^\top J_{\overline{\mu}}^\top J_{\overline{\mu}}(\nabla+a_{\overline{\mu}})\chi}{\psi_i}_{L^2(\R^3)}.
    \end{align*}
    We conclude that, in the weak sense,
    \begin{equation*}
        (-\nabla+a_\mu)^\top J_\mu^\top J_\mu(\nabla+a_\mu)\psi_i=\phi_i.
    \end{equation*}
    We deduce that $\nabla^\top J_\mu^\top J_\mu\nabla\psi_i\in L^2(\R^3)$.
    Since $J_\mu(x)=\frac{1}{1+\mu}I_3$ for $\abs{x}\gg1$, we deduce that $\Delta\psi_i$ is square integrable near infinity and hence that $\psi_i$ is $H^2$ outside a compact set.
    It remains to prove that $\psi_i\in H^2_{\loc}(\R^3)$.
    To apply local elliptic regularity (see \cite[Theorem 17.2.7]{hormanderAnalysisLinearPartial2003}), we use the coercivity property recalled above.
    Recall that, for some $c>0$ independent of $x$ and $\xi$, one has  
    \begin{equation*}
        \Re(J_{\overline{\mu}}(x)\xi)^*J_\mu(x)\xi+\frac{\Re\mu}{\Im\mu}\Im (J_{\overline{\mu}}(x)\xi)^* J_\mu(x)\xi\geq c\abs{\xi}^2.
    \end{equation*} 
    In particular, denoting by $\epsilon(\Im\mu)$ the sign of $\Im\mu$, we obtain
    \begin{equation*}
        \Re(\xi^*(-i\epsilon(\Im\mu)\mu J_\mu(x)^\top J_\mu(x))\xi)\geq c\abs{\Im\mu} \abs{\xi}^2.
    \end{equation*}
    We conclude that $\psi\in H^2(\R^3)$. 
    Finally, recall that for all $\phi\in H^1(\R^3)$,
    \begin{equation*}
        \norm{\nabla\phi}_{L^2}\lesssim\norm{(\alpha\cdot\nabla_\mu)\phi}_{L^2}+\norm{\phi}_{L^2}.
    \end{equation*}
    Applying this with $\phi=\partial_{x_j}\psi$ and using that 
    \begin{equation*}
        \norm{[\alpha\cdot\nabla_\mu,\partial_{x_j}]\psi}_{L^2}\lesssim\norm{\psi}_{H^1}
    \end{equation*}
    we obtain \eqref{EllipticEstimate}.
    
    Let $\phi\in H^1(\Omega)$ and set $\psi:=(\D_\mu-z)^{-1}\phi$.
    Pick $\chi\in C^2_c(\set{F=0})$ such that $\chi=1$ in a neighborhood of $\Ob$. 
    First, $e_\Omega(1-\chi)\psi\in H^1(\R^3)$ and
    \begin{equation*}
        (\beta-i\alpha\cdot\nabla_\mu-z)e_\Omega(1-\chi)\psi=e_\Omega(1-\chi)\phi+e_\Omega(i\alpha\cdot(\nabla\chi))\psi.
    \end{equation*}
    Thanks to \eqref{EllipticEstimate} we deduce that $e_\Omega(1-\chi)\psi\in H^2(\R^3)$ and 
    \begin{align*}
        \norm{(1-\chi)\psi}_{H^2(\Omega)}&\lesssim\norm{(1-\chi)\phi+(i\alpha\cdot(\nabla\chi))\psi-(\beta-z)(1-\chi)\psi}_{H^1(\Omega)}+\norm{(1-\chi)\psi}_{H^1(\Omega)}\\
        &\lesssim\norm{\phi}_{H^1(\Omega)}.
    \end{align*}
    Second,
    \begin{align*}
        \D(\chi\psi)&=z\chi\psi+(\D_\mu-z)(\chi\psi)\\
        &=z\chi\psi-i\alpha\cdot(\nabla\chi)\psi+\chi\phi.
    \end{align*}
    Since $\D^{-1}$ is bounded from $H^1(\Omega)$ to $H^2(\Omega)$, we deduce that $\chi\psi\in H^2(\Omega)$ and
    \begin{align*}
        \norm{\chi\psi}_{H^2(\Omega)}
        &\lesssim\norm{\psi}_{H^1(\Omega)}+\norm{\phi}_{H^1(\Omega)}\\
        &\lesssim\norm{\phi}_{H^1(\Omega)}.
    \end{align*}
    This concludes the proof.
\end{proof}

\printbibliography

\end{document}